\documentclass[11pt,reqno]{amsart}

\usepackage[utf8]{inputenc}
\usepackage[T1]{fontenc}
\usepackage{amsmath,amssymb,amsfonts,amsthm,mathrsfs}
\usepackage[margin=2.7cm]{geometry}
\usepackage{graphicx}
\usepackage{booktabs}
\usepackage[pagewise]{lineno}
\usepackage[colorlinks=true,
            pdfstartview=FitV,
            linkcolor=blue,
            citecolor=blue,
            urlcolor=blue]{hyperref}
\usepackage{orcidlink}
\usepackage{amsaddr}
\usepackage{xcolor}
\usepackage[normalem]{ulem}
\usepackage{todonotes}
\usepackage{comment}
\usepackage{xcolor}
\theoremstyle{plain}
\newtheorem{theorem}{Theorem}[section]
\newtheorem{lemma}[theorem]{Lemma}
\newtheorem{proposition}[theorem]{Proposition}
\newtheorem{corollary}[theorem]{Corollary}

\theoremstyle{definition}
\newtheorem{definition}[theorem]{Definition}

\theoremstyle{remark}
\newtheorem{remark}[theorem]{Remark}
\newtheorem{observation}[theorem]{Observation}

\newcommand{\R}{\mathbb{R}}
\newcommand{\C}{\mathbb{C}}

\newcommand{\calC}{\mathcal{C}}
\newcommand{\calA}{\mathcal{A}}

\newcommand{\calI}{\mathcal{I}}

\definecolor{ColorEdward}{rgb}{0.4,0.6,0.7}

\title[]{Existence and approximation of heteroclinic connections in a delayed enzyme-mediated replication model exhibiting \(\tau\)-tipping}

\author[A. Gómez, N. Morales, J. Sardanyés, E. A. Turner and M. Zamora]
{{Adrian Gómez$^{1}$\orcidlink{0000-0002-2978-4465}, Nolbert Morales$^{2}$\orcidlink{0009-0009-8114-1537}, Josep Sardanyés$^{3}$\orcidlink{0000-0001-7225-5158}\\ Edward A. Turner$^{4\star}$\orcidlink{0000-0002-2959-9227}, \MakeLowercase{and} Manuel Zamora$^{5}$}}

\thanks{$\star$Corresponding author: \texttt{edward.turner@uvm.cl}}

\address{\footnotesize
$^{1}$Universidad del Bío-Bío, Facultad de Ciencias, Departamento de Matemática, Concepción, Chile\\
$^{2}$Universidad San Sebasti\'an, Facultad de Ingenier\'ia, Lago Panguipulli 1390, Puerto Montt, Chile\\
$^{3}$Centre de Recerca Matem\`atica, Edifici C, Campus de Bellaterra, 08193 Cerdanyola del Vall\`es, Spain\\
$^{4}$Universidad Viña del Mar, Facultad de Ciencias Jurídicas, Sociales y de la Educación,\\ Diego Portales 90, Viña del Mar, Chile\\
$^{5}$Departaent of Mathematics, University of Oviedo, Polytechnic School of Engineering (EPI),\\ Campus of Viesques, Gijón, Spain}


\begin{document}

\maketitle

\begin{abstract}
Viral RNA replication depends on polymerases whose production and functional activation introduce delays into genome amplification. Recent models show that these delays can induce extinction by reorganizing the basins of attraction of extinction and persistence, a phenomenon termed $\tau$-tipping. Here, we characterize the heteroclinic connections in a minimal model exhibiting this phenomenon, in which a replicator produces the polymerase that mediates its amplification. For a degradation rate $0<\varepsilon<1/3$, the system has three equilibria: extinction, $P_0$, an intermediate threshold state, $P_-$, and persistence, $P_+$. We prove that $P_0$ and $P_+$ remain locally asymptotically stable for every $\tau\geq0$. At $P_-$, a simple, strictly dominant positive characteristic root determines a one-dimensional strong unstable manifold. Its branches form monotone heteroclinic connections to $P_+$ and $P_0$ for every delay. Below an explicit spectral threshold $\tau_0(\varepsilon)$, these connections are unique up to time translation and exhaust all nonconstant complete trajectories emerging from $P_-$. This threshold governs uniqueness, not extinction tipping. We also derive two-term backward asymptotic expansions and construct explicit upper solutions yielding rigorous descending enclosures through monotone iteration, with a finite-interval implementation for numerical approximation. These results complement previous numerical observations of $\tau$-tipping by establishing the persistence of two ordered routes away from the threshold state, while both terminal equilibria remain stable. They characterize the outgoing heteroclinic structure without determining the delay-dependent boundary separating the basins.
\end{abstract}

% Lista de revistas posibles, ordenadas por scope:
% 1. Journal of Mathematical Biology
% 2. SIAM Journal on Applied Dynamical Systems
% 3. Journal of Differential Equations
% 4. Discrete and Continuous Dynamical Systems - Series A
% 5. Nonlinearity
% 6. SIAM Journal on Applied Mathematics.

% Lista de revistas posibles, ordenadas por impacto:
% 1. Journal of Differential Equations
% 2. Journal of Mathematical Biology
% 3. SIAM Journal on Applied Dynamical Systems
% 4. SIAM Journal on Applied Mathematics
% 5. Nonlinearity
% 6. Discrete and Continuous Dynamical Systems - Series A

% =============================================================================
\section{Introduction}
% =============================================================================

The persistence of an RNA-replicating population depends on the coordination between genome amplification and the production and functional activation of its replication machinery. Classical studies of viral persistence and extinction have focused on mutation, replication fidelity, and population composition, identifying transitions such as the error threshold \cite{Eigen1971,Eigen1989}, lethal mutagenesis \cite{Loeb1999,Bull2007}, and lethal defection \cite{Domingo2018}. Experimental evidence supporting these mechanisms has been reported in several RNA viruses \cite{Crotty2001,Sierra2007,Ortega2013,Baranovich2013,Kabinger2021}. Although these frameworks elucidate how mutation and selection affect viral populations, they generally do not explicitly resolve the time required to produce and activate the molecular machinery responsible for genome amplification.

This temporal aspect is particularly relevant to RNA viruses whose genome amplification depends on a virus-encoded RNA-dependent RNA polymerase (RdRp) \cite{Daijogo2011,Klema2015}. Before supporting replication, the polymerase must be translated by host ribosomes and, depending on the virus, undergo proteolytic processing, chaperone-assisted folding, post-translational modification, and assembly into intracellular replication complexes \cite{Daijogo2011,Klema2015,Mine2012,Wang2025,Miller2011}. Moreover, in positive-sense RNA viruses, the genome serves as both messenger RNA and replication template, and the transition between these functions can further separate genome expression from amplification \cite{Svitkin2005,Gamarnik1998}. These processes introduce a delayed positive-feedback loop: genomes direct polymerase production, while functionally available polymerase mediates the amplification of genomes.

Turner et al.~\cite{TurnerPRE} incorporated this feedback into a quasispecies model coupling master and polymerase-defective mutant genomes to a shared, master-derived RdRp. They showed that increasing the delay in polymerase availability can redirect populations from persistence toward extinction at fixed mutation and replication parameters. This mechanism, termed $\tau$-tipping, involves a delay-induced reorganization of basins of attraction without changes in the equilibrium coordinates. A subsequent extension allowed both master and mutant genomes to encode functional polymerases and recovered delay-induced extinction in this more general setting \cite{TurnerExtension}. Together, these studies identify the timing of functional polymerase availability as an independent dynamical control parameter and show that $\tau$-tipping can occur both under functional complementation and when mutants produce their own polymerases.

To isolate the dynamical structure supporting this mechanism, the first study also introduced a minimal two-variable model coupling a single replicator to the polymerase it produces \cite{TurnerPRE}. This reduction retains the delayed positive feedback and the bistability between extinction and persistence, while allowing a more detailed mathematical analysis. In its bistable regime, an intermediate unstable positive equilibrium acts as a threshold between RNA persistence and extinction. Here, we study the complete trajectories emerging from this threshold state and establish the existence of two ordered heteroclinic connections to the stable equilibria. This analysis complements the previous numerical studies by characterizing the two branches of its dominant strong unstable manifold. 

Motivated by these questions, we consider the minimal delayed genome--polymerase system introduced in~\cite{TurnerPRE},
\begin{equation}\label{eq:model}
\begin{split}
x'(t)&=x(t)y(t-\tau)(1-x(t))-\varepsilon x(t),\\[1mm]
y'(t)&=x(t)(1-y(t))-\varepsilon y(t),
\end{split}
\end{equation}
where $\varepsilon>0$ and $\tau\geq0$. Here, $x(t)$ and $y(t)$ denote the concentrations of replicating RNA genomes and genome-encoded RdRp, respectively. Their production is constrained by logistic-like factors, $1-x(t)$ and $1-y(t)$, representing finite intracellular resources, such as nucleotides for RNA replication and amino acids for polymerase synthesis. For simplicity, both carrying capacities are normalized to one; this choice fixes the concentration scales without changing the qualitative dynamics. Genomes direct polymerase production, while their amplification depends on the delayed polymerase concentration $y(t-\tau)$, representing a finite lag before the enzyme contributes to replication.

The common loss parameter $\varepsilon$ summarizes RNA and protein degradation, dilution, and other clearance processes relevant to the biological setting. The delay $\tau$ represents the effective interval associated with polymerase production and functional activation, potentially encompassing translation, folding, maturation, intracellular localization, replication-complex assembly, and the transition from translation to RNA replication. These processes are represented collectively rather than resolved individually. Importantly, an explicit delay cannot generally be replaced by a reduction in replication efficiency: for $\tau>0$, the dynamics depend on past states and evolve in an infinite-dimensional history space. Although the equilibrium coordinates remain unchanged, the delay can modify the characteristic spectrum and the geometry of the invariant manifolds governing extinction and persistence~\cite{TurnerPRE}.

The steady states make the extinction--persistence structure of the model explicit. Since an equilibrium is represented by a constant history, $y(t-\tau)=y(t)$, and hence its position is independent of the delay. For $0<\varepsilon<1/3$, system \eqref{eq:model} has the extinction equilibrium $P_0=(0,0)$ and two positive equilibria
\begin{equation}\label{equilibrios}
    P_\pm=(x_\pm,y_\pm)=\left(x_\pm,\frac{x_\pm}{x_\pm+\varepsilon}\right),
\qquad
x_\pm=\frac{1}{2}\left[(1-\varepsilon)\pm\sqrt{1-2\varepsilon-3\varepsilon^2}\right].
\end{equation}
They satisfy
\[
P_0<P_-<P_+
\]
componentwise. The local stability of these equilibria and the associated bifurcation structure were explored numerically in \cite{TurnerPRE}, providing the dynamical picture that motivates the present analysis. The equilibrium $P_0$ represents complete extinction, while $P_+$ represents sustained activity of the genome--polymerase feedback. As established below, both are locally asymptotically stable for every $\tau\geq0$. By contrast, $P_-$ is unstable and acts as the threshold state separating trajectories that lose the replication machinery from those that sustain it.
At $\varepsilon=1/3$, the two positive equilibria coalesce at $(1/3,1/2)$ in a saddle--node bifurcation, whereas no positive equilibrium exists for $\varepsilon>1/3$. Thus, $0<\varepsilon<1/3$ is precisely the bistable regime in which extinction and persistence coexist, separated by an intermediate unstable threshold.

Within this bistable regime, numerical simulations indicate that varying $\tau$ shifts the extinction--persistence basin boundary without moving the equilibria \cite{TurnerPRE}. They also suggest two complete orbits issuing from $P_-$: an upper branch approaching $P_+$ and a lower branch approaching $P_0$, describing the principal routes from the threshold state toward persistence and extinction. For $\tau=0$, these are the two unstable-manifold branches of the planar saddle. For $\tau>0$, however, the phase space consists of history segments, and additional unstable spectral modes may occur at $P_-$. Numerical stability analyses and phase portraits therefore cannot establish the existence and terminal limits of these ordered connections for arbitrary delays. A rigorous proof for every $\tau\geq0$ requires a functional-analytic construction in the infinite-dimensional history space.

Our analysis of the two connections begins with a local construction near $P_-$. The functional setting is introduced in Section~\ref{sec:basic}, while the decisive spectral property is established in Section~\ref{sec:spectrum}: the characteristic equation at $P_-$ has a positive real root $\lambda_u$ that is simple and strictly dominant in real part, although additional unstable characteristic roots may be present.
The associated eigenfunction is strictly positive throughout the delay interval. Using this information, in Section~\ref{sec:heteroclinics} we apply the leading unstable manifold theorem for maps in Banach spaces developed by Krisztin, Walther, and Wu~\cite[Appendix~I, Theorem~I.4]{KrisztinWaltherWu1999} to a fixed-time map of the semiflow; Baker and Röst employed an analogous $\gamma$-unstable manifold construction for a delayed logistic equation~\cite{BakerRost2020}. This yields a one-dimensional $C^1$ strong unstable manifold whose two local branches lie strictly above and below, respectively, the constant history $\widehat{P_-}$.

The global part of the argument, also developed in Section~\ref{sec:heteroclinics}, uses the order structure of the model and the theory of monotone semiflows; see \cite[Chapters~1, 2, and~5]{Smith1995}. The semiflow is order preserving on the phase-space histories taking values in the positively invariant square $[0,1]^2$. Comparison of each complete orbit with its positive time translates shows that the upper branch is componentwise nondecreasing, whereas the lower branch is componentwise nonincreasing. Since both branches remain bounded, their forward limits must be equilibria, and the ordering $P_0<P_-<P_+$ identifies these limits as $P_+$ and $P_0$, respectively. This gives the two heteroclinic connections for every $\tau\geq0$. Below the first spectral crossing delay $\tau_0(\varepsilon)$, we obtain a stronger classification: every nonconstant complete solution with backward limit $P_-$ is a time translate of one of these two branches, and no other heteroclinic connection exists among the three equilibria.

In Section~\ref{sec:asymptotics}, we adapt the bilateral Laplace-transform method of \cite[Lemma~28]{GomezTrofimchuk2011} to obtain two-term backward expansions with a positive dominant mode and an explicit quadratic correction. Independent of the local invariant-manifold parametrization, these expansions provide the ordering needed for approximation.

Section~\ref{sec:iteration} develops a vector-valued, first-order adaptation of the monotone integral iteration of Wu and Zou \cite{WuZou2001}. Its unilateral Green operator accommodates locally absolutely continuous upper solutions satisfying the differential inequality almost everywhere, avoiding the derivative-jump difficulty discussed in \cite{WuZouErratum2008}. Corrected exponential tails and monotone transitions yield explicit two-component upper solutions, while the asymptotics place a translated heteroclinic below each profile, ensuring rigorous descending enclosures. We also provide a consistent finite-interval truncation for computation and discuss further directions in Section~\ref{sec:discussion}.

% =============================================================================
\section{Phase space, invariance, and order}
\label{sec:basic}
% =============================================================================

Accordingly, we formulate the dynamics on the Banach space $\calC=C([-\tau,0],\R^2)$ endowed with the supremum norm. For a continuous trajectory $z(t)=(x(t),y(t))$, the state at time $t$ is represented by its history segment
\[
z_t(\theta)=z(t+\theta),\qquad \theta\in[-\tau,0].
\]
With this notation, system~\eqref{eq:model} takes the functional differential form
\[
z'(t)=G(z_t),
\]
where, for $\phi=(\phi_1,\phi_2)\in\calC$,
\begin{equation}\label{eq:functional-G}
G(\phi)=
\begin{pmatrix}
\phi_1(0)\phi_2(-\tau)(1-\phi_1(0))-\varepsilon\phi_1(0)\\[1mm]
\phi_1(0)(1-\phi_2(0))-\varepsilon\phi_2(0)
\end{pmatrix}.
\end{equation}
Each vector $p\in\R^2$ will be identified with the constant history $\widehat p\in\calC$ defined by $\widehat p(\theta)=p$. We equip $\calC$ with the pointwise partial order inherited from $\R^2$: for $\phi,\psi\in\calC$, we write $\phi\leq\psi$ whenever $\phi_i(\theta)\leq\psi_i(\theta)$ for every $\theta\in[-\tau,0]$ and $i=1,2$.

The scaling of the variables singles out the unit square as the natural state domain of the model. Accordingly, we consider the closed subset of admissible histories
\[
\calC_{[0,1]^2}:=C([-\tau,0],[0,1]^2).
\]
Before studying the equilibria and the order structure of the semiflow, we verify that solutions starting from this set remain in it and are defined for all forward times.

\begin{proposition}
\label{prop:wellposed}
For every $\phi\in\calC$, system \eqref{eq:model} has a unique maximal solution depending continuously on the initial history. If $\phi\in\calC_{[0,1]^2}$, then this solution is defined for all $t\geq0$ and
\[
z_t\in\calC_{[0,1]^2}
\qquad\text{for every }t\geq0.
\]
Consequently, system \eqref{eq:model} generates a continuous semiflow on $\calC_{[0,1]^2}$.
\end{proposition}
\begin{proof}
The evaluation maps
$\phi\mapsto\phi_1(0),$ $\phi\mapsto\phi_2(0),$ $\phi\mapsto\phi_2(-\tau)$
are bounded linear maps on $\calC$. Since $G$ is a polynomial combination of these maps, $G\in C^\infty(\calC,\R^2)$ and is therefore locally Lipschitz. Standard theory for retarded functional differential equations gives, for each $\phi\in\calC$, a unique maximal solution depending continuously on the initial history \cite[Chapter~VII]{DiekmannEtAl1995}.

Let $\phi\in\calC_{[0,1]^2}$, and let $z(t)=(x(t),y(t))$ denote the corresponding maximal solution. We first show that both components remain nonnegative. The first equation can be written as
\[
x'(t)
=
x(t)\bigl[y(t-\tau)(1-x(t))-\varepsilon\bigr],
\]
and therefore
\[
x(t)
=
\phi_1(0)
\exp\left(
\int_0^t
\bigl[y(s-\tau)(1-x(s))-\varepsilon\bigr]\,ds
\right)
\geq0,
\]
throughout the interval of existence. For the second component, write
\[
y'(t)+(x(t)+\varepsilon)y(t)=x(t).
\]
The variation-of-constants formula gives
\[
y(t)=e^{-A(t)}
\left[
\phi_2(0)+\int_0^t e^{A(s)}x(s)\,ds
\right],\qquad A(t)=\int_0^t(x(s)+\varepsilon)\,ds.
\]
Since $\phi_2(0)\geq0$ and $x(t)\geq0$, it follows that $y(t)\geq0$.

It remains to exclude escape through the upper boundary of the square. Suppose, to the contrary, that the solution leaves $[0,1]^2$, and let $t_*>0$ be its first exit time. Positivity rules out an exit through either lower face, so at least one component of $z(t_*)$ must equal $1$. If $x(t_*)=1$, first contact with the upper face requires $x'(t_*)\geq0$, whereas the first equation gives
\[
x'(t_*)=y(t_*-\tau)(1-1)-\varepsilon=-\varepsilon<0,
\]
a contradiction.
\begin{comment}
Suppose now, by contradiction, that the solution leaves the square
$[0,1]^2$. Let
\[
t_*=
\inf\bigl\{t>0:z(t)\notin[0,1]^2\bigr\}
\]
be its first exit time. By continuity,
\[
z(s)\in[0,1]^2,
\qquad -\tau\leq s\leq t_*,
\]
and $z(t_*)$ belongs to the boundary of the square. Since both components
remain nonnegative, the first exit can only occur through one of the upper
faces.

If $x(t_*)=1$, then $x(t)<1$ for $t<t_*$ sufficiently close to $t_*$, and
hence
\[
x'(t_*)\geq0.
\]
On the other hand, the first equation gives
\[
x'(t_*)
=
y(t_*-\tau)(1-1)-\varepsilon
=
-\varepsilon<0,
\]
which is a contradiction.
\end{comment}
Similarly, if $y(t_*)=1$, then first contact requires $y'(t_*)\geq0$, but
\[
y'(t_*)=x(t_*)(1-1)-\varepsilon=-\varepsilon<0.
\]
Thus no such exit time exists, and $z_t\in\calC_{[0,1]^2}$ throughout the maximal interval of existence.
Finally, $G$ is bounded on $\calC_{[0,1]^2}$. The continuation theorem for retarded functional differential equations therefore rules out a finite maximal existence time, and the solution is defined for every $t\geq0$. Uniqueness and continuous dependence on the initial history then show that the solution operators
\[
S(t)\phi=z_t,\qquad t\geq0,
\]
define a continuous semiflow on $\calC_{[0,1]^2}$.
\end{proof}
Together with uniqueness and continuous dependence on the initial history, this shows that the solution operators define a continuous semiflow on $\calC_{[0,1]^2}$.

The equilibrium configuration of system~\eqref{eq:model}, derived in~\cite{TurnerPRE}, provides the reference states for the spectral and order-theoretic analysis below. To fix the relevant parameter regime, we briefly recall its algebraic characterization. At an equilibrium $p=(x,y)$, system~\eqref{eq:model} reduces to
\[
xy(1-x)-\varepsilon x=0,
\qquad
x(1-y)-\varepsilon y=0.
\]
If $x=0$, the second equation gives $y=0$, yielding the extinction equilibrium $P_0$. If $x>0$, the two equations imply
\[
y(1-x)=\varepsilon,
\qquad
y=\frac{x}{x+\varepsilon},
\]
and substitution gives
\[
x^2-(1-\varepsilon)x+\varepsilon^2=0.
\]
The discriminant of this polynomial is
\[
(1-\varepsilon)^2-4\varepsilon^2
=(1+\varepsilon)(1-3\varepsilon).
\]
Consequently, positive equilibria exist precisely when $0<\varepsilon\leq1/3$. For $0<\varepsilon<1/3$, the two roots are the values $x_\pm$ in \eqref{equilibrios} and determine the distinct equilibria $P_-$ and $P_+$. At $\varepsilon=1/3$, these equilibria coalesce at $(1/3,1/2)$, whereas for $\varepsilon>1/3$ no positive equilibrium exists.

\begin{observation}
\label{obs:equilibrium-order}
For $0<\varepsilon<1/3$, we have $0<x_-<\varepsilon<x_+<1$ and $0<y_-<y_+<1.$ Indeed, if
\[
p(x)=x^2-(1-\varepsilon)x+\varepsilon^2,
\]
then
\[
p(\varepsilon)=\varepsilon(3\varepsilon-1)<0,
\]
so $x_-<\varepsilon<x_+$. The remaining inequalities follow from the Vieta relations and the monotonicity of $x\mapsto x/(x+\varepsilon)$.
\end{observation}

The invariant phase space is naturally ordered, and the global arguments below require this order to be preserved by the dynamics. Let $S(t)\phi=z_t(\phi)$ denote the semiflow established above. Its comparison property is recorded in the following proposition.

\begin{proposition}
\label{prop:order-preserving}
The semiflow on $\calC_{[0,1]^2}$ is order preserving. More precisely, if $\phi,\psi\in\calC_{[0,1]^2}$ and $\phi\leq\psi$, then
\[
S(t)\phi\leq S(t)\psi,\qquad t\geq0.
\]
\end{proposition}

\begin{proof}
By Proposition~\ref{prop:wellposed}, $\calC_{[0,1]^2}$ is positively invariant and the semiflow is defined there for every $t\geq0$. It therefore remains to verify the Kamke quasimonotonicity condition for $G$.
Let $\phi,\psi\in\calC_{[0,1]^2}$ with $\phi\leq\psi$. If $\phi_1(0)=\psi_1(0)=c,$ then
\[
G_1(\psi)-G_1(\phi)=c(1-c)\bigl(\psi_2(-\tau)-\phi_2(-\tau)\bigr)\geq0,
\]
because $c\in[0,1]$ and $\psi_2(-\tau)\geq\phi_2(-\tau)$. Similarly, if $\phi_2(0)=\psi_2(0)=d,$ then
\[
G_2(\psi)-G_2(\phi)=(1-d)\bigl(\psi_1(0)-\phi_1(0)\bigr)\geq0,
\]
since $d\in[0,1]$ and $\psi_1(0)\geq\phi_1(0)$.

Thus, whenever $\phi\leq\psi$ and their $i$th components agree at the current time, one has $G_i(\phi)\leq G_i(\psi)$. Hence $G$ satisfies the Kamke quasimonotonicity condition on $\calC_{[0,1]^2}$. The comparison theorem for cooperative retarded functional differential equations now gives
\[
S(t)\phi\leq S(t)\psi,\qquad t\geq0;
\]
see \cite[Chapter~5]{Smith1995}.
\end{proof}

% =============================================================================
\section{Characteristic equations and the dominant unstable mode}
\label{sec:spectrum}
% =============================================================================
The phase-space and order-theoretic framework is now in place. We next turn to the spectral information needed to describe the local dynamics near the equilibria and, in particular, to isolate the dominant unstable direction at the threshold state $P_-$. Since the two positive equilibria have the same algebraic form, we begin by deriving their characteristic equation simultaneously.

Let $P=(a,b)$ denote either $P_-$ or $P_+$, and introduce the perturbations
\[
x(t)=a+u(t),\qquad y(t)=b+v(t).
\]
The equilibrium relation $b(1-a)=\varepsilon$ simplifies the linear terms. Retaining only terms of first order in $(u,v)$ gives
\begin{equation}
\label{eq:linear-positive}
\begin{split}
u'(t)&=-ab\,u(t)+a(1-a)v(t-\tau),\\[1mm]
v'(t)&=(1-b)u(t)-(a+\varepsilon)v(t).
\end{split}
\end{equation}
The exponential ansatz $(u,v)=e^{\lambda t}(U,V)$ reduces \eqref{eq:linear-positive} to a homogeneous algebraic system for $(U,V)$. A nontrivial solution exists precisely when its determinant vanishes, which yields the characteristic equation
\begin{equation}\nonumber
\Delta_P(\lambda)
=(\lambda+ab)(\lambda+a+\varepsilon)
-a(1-a)(1-b)e^{-\lambda\tau}=0.
\end{equation}
The equilibrium identities imply $a(1-a)(1-b)=\varepsilon^2,$ and therefore
\begin{equation}
\label{eq:char-positive}
\Delta_P(\lambda)
=(\lambda+ab)(\lambda+a+\varepsilon)
-\varepsilon^2e^{-\lambda\tau}=0.
\end{equation}
At $\lambda=0$, equation \eqref{eq:char-positive} gives $\Delta_{P_\pm}(0)=x_\pm^2-\varepsilon^2.$ Thus, Observation~\ref{obs:equilibrium-order} yields
\[
\Delta_{P_-}(0)<0<\Delta_{P_+}(0).
\]
This difference anticipates the distinct spectral roles of the two positive equilibria: $P_+$ is stable, whereas $P_-$ possesses a positive characteristic root. We first complete the stability analysis of the two terminal equilibria and then turn to the dominant unstable mode at $P_-$.

\subsection{The stable equilibria \texorpdfstring{$P_0$ and $P_+$}{P0 and P+}}

The extinction equilibrium can be treated directly. At $P_0$, the delayed coupling does not contribute to the linearization, which reduces to
\[
u'=-\varepsilon u,
\qquad
v'=u-\varepsilon v.
\]
Its characteristic equation is $(\lambda+\varepsilon)^2=0$, so $P_0$ is locally asymptotically stable for every $\tau\geq0$. Stability of the positive equilibrium $P_+$ follows from a simple modulus estimate.

\begin{proposition}
\label{prop:pplus-stable}
Let $0<\varepsilon<1/3$ and $\tau\geq0$. Every characteristic root at $P_+$ has negative real part. Consequently, $P_+$ is locally asymptotically stable.
\end{proposition}

\begin{proof}
For convenience, set $a_+=x_+y_+,$ $b_+=x_++\varepsilon.$ By \eqref{equilibrios}, $a_+b_+=x_+^2>\varepsilon^2.$
Suppose that $\lambda=\alpha+i\beta$ is a characteristic root with $\alpha\geq0$. Taking absolute values in \eqref{eq:char-positive} gives
\[
|\lambda+a_+|\,|\lambda+b_+|
=\varepsilon^2e^{-\alpha\tau}\leq\varepsilon^2.
\]
On the other hand,
\[
|\lambda+a_+|\,|\lambda+b_+|
\geq a_+b_+=x_+^2>\varepsilon^2,
\]
a contradiction. Hence every characteristic root lies in the open left half-plane.
\end{proof}

\begin{lemma}[Dominant stable mode at $P_+$]
\label{lem:dominant-stable-root-plus}
Let $0<\varepsilon<1/3$ and $\tau\geq0$. Set
\[
a_+=x_+y_+,
\qquad b_+=x_++\varepsilon,
\qquad k_+=x_+(1-x_+),
\qquad m_+=1-y_+.
\]
Then, the characteristic equation at $P_+$,
\[
\Delta_+(\lambda)
=(\lambda+a_+)(\lambda+b_+)
-\varepsilon^2e^{-\lambda\tau}=0,
\]
has exactly one real root $\lambda_s$ in $(-a_+,0)$. This root is simple
and strictly dominant: every other characteristic root $\lambda$ satisfies
$\operatorname{Re}\lambda<\lambda_s.$
An eigenvector associated with $\lambda_s$ is
$$q_s=\begin{pmatrix}1\\[1mm]d_s\end{pmatrix},
\qquad
d_s=\frac{m_+}{\lambda_s+b_+}>0.$$
In particular, $q_s\gg0$.
\end{lemma}

\begin{proof}
The equilibrium identities give
\[a_+=\frac{x_+^2}{x_++\varepsilon}<x_+<b_+,
\qquad
a_+b_+=x_+^2>\varepsilon^2.\]
Thus $0<a_+<b_+$. To locate the rightmost root, consider
\[
h_+(s)=(s+a_+)(s+b_+)e^{s\tau},
\qquad s\geq-a_+.
\]
For $s>-a_+$, both factors $s+a_+$ and $s+b_+$ are positive, and
\[
h_+'(s)=h_+(s)
\left(\frac{1}{s+a_+}+\frac{1}{s+b_+}+\tau\right)>0.
\]
Moreover,
\[
h_+(-a_+)=0<\varepsilon^2
<x_+^2=h_+(0).
\]
Hence there is exactly one $\lambda_s\in(-a_+,0)$ with
$h_+(\lambda_s)=\varepsilon^2$. The identity
$h_+(s)-\varepsilon^2=e^{s\tau}\Delta_+(s)$ shows that this is
equivalent to $\Delta_+(\lambda_s)=0$.

The same monotonicity identifies this root as the dominant one. Let
$\lambda=\alpha+i\beta$ be a characteristic root with
$\alpha\geq\lambda_s$. Then $\alpha>-a_+$, and the characteristic
equation implies
\[
\varepsilon^2
=|\lambda+a_+|\,|\lambda+b_+|e^{\alpha\tau}
\geq(\alpha+a_+)(\alpha+b_+)e^{\alpha\tau}
=h_+(\alpha).
\]
Because $h_+$ is strictly increasing and
$h_+(\lambda_s)=\varepsilon^2$, we must have
$\alpha\leq\lambda_s$. Thus $\alpha=\lambda_s$. Equality in the
modulus estimate is then possible only if $\beta=0$, so
$\lambda=\lambda_s$. Every other characteristic root therefore lies
strictly to its left.

To see that $\lambda_s$ is simple, differentiate the relation between
$h_+$ and $\Delta_+$ at $s=\lambda_s$. Since
$\Delta_+(\lambda_s)=0$, we obtain
\[
\Delta_+'(\lambda_s)
=e^{-\lambda_s\tau}h_+'(\lambda_s)>0.
\]

Finally, the second row of the eigenvalue equation gives
$(\lambda_s+b_+)d_s=m_+$. Here $m_+>0$, while
$\lambda_s+b_+>b_+-a_+>0$. The first row then follows from
$\Delta_+(\lambda_s)=0$ and $k_+m_+=\varepsilon^2$.
Consequently $d_s>0$ and $q_s\gg0$.
\end{proof}

It will be convenient below to write the characteristic matrix at $P_+$
as
\begin{equation}
\label{eq:characteristic-matrix-plus}
\mathscr M_+(z)
=
\begin{pmatrix}
z+a_+ & -k_+e^{-z\tau}\\[1mm]
-m_+  & z+b_+
\end{pmatrix},
\qquad
\det\mathscr M_+(z)=\Delta_+(z).
\end{equation}

\subsection{The threshold equilibrium \texorpdfstring{$P_-$}{P-}}

The spectral picture changes at $P_-$. Introduce the coefficients
\begin{equation}\nonumber
a_-=x_-y_-,
\qquad
b_-=x_-+\varepsilon,
\qquad
c=\varepsilon^2.
\end{equation}
Then the characteristic equation at $P_-$ becomes
\begin{equation}
\label{eq:char-minus}
\Delta_-(\lambda)
=(\lambda+a_-)(\lambda+b_-)-ce^{-\lambda\tau}=0.
\end{equation}
In contrast with the estimate at $P_+$, Observation~\ref{obs:equilibrium-order} gives $a_-b_-=x_-^2<c.$

\begin{lemma}
\label{lem:dominant-positive-root}
Let $0<\varepsilon<1/3$ and $\tau\geq0$. Equation~\eqref{eq:char-minus} has a unique positive real root $\lambda_u$. This root is simple and strictly dominant: if $\lambda$ is any other characteristic root, then
\[
\operatorname{Re}\lambda<\lambda_u.
\]
\end{lemma}

\begin{proof}
For real $\lambda\geq0$, we have $\Delta_-(0)=x_-^2-\varepsilon^2<0.$
Moreover, the delayed term $ce^{-\lambda\tau}$ remains bounded, whereas $(\lambda+a_-)(\lambda+b_-)$ grows quadratically. Hence $\Delta_-(\lambda)>0$ for all sufficiently large $\lambda$. In addition,
\[
\Delta_-'(\lambda)
=
2\lambda+a_-+b_-+\tau c e^{-\lambda\tau}
>0
\]
on $[0,\infty)$. By continuity and strict monotonicity, $\Delta_-$ has exactly one positive real root $\lambda_u$. Since $\Delta_-'(\lambda_u)>0$, this root is simple.

To establish dominance, let $\lambda=\alpha+i\beta$ be any characteristic root. If $\alpha<0$, then $\alpha<\lambda_u$ immediately, so it remains to consider roots in the closed right half-plane. Assume therefore that $\alpha\geq0$. Taking absolute values in \eqref{eq:char-minus} gives
\[
|\lambda+a_-|\,|\lambda+b_-|e^{\alpha\tau}=c.
\]
Define $h(s)=(s+a_-)(s+b_-)e^{s\tau},$ for $s\geq0.$ Since $a_-,b_->0$ and $\tau\geq0$, the function $h$ is strictly increasing. Moreover,
\[
h(\alpha)\leq|\lambda+a_-|\,|\lambda+b_-|e^{\alpha\tau}=c=h(\lambda_u),
\]
where the last equality follows from the fact that $\lambda_u$ is a real root of \eqref{eq:char-minus}. It follows that $\alpha\leq\lambda_u$.
If $\alpha=\lambda_u$, then equality must hold throughout the preceding estimate. In particular,
\[
|\lambda+a_-|=\alpha+a_-,
\qquad
|\lambda+b_-|=\alpha+b_-,
\]
which forces $\beta=0$. Hence $\lambda=\lambda_u$. Therefore every characteristic root distinct from $\lambda_u$ satisfies $\operatorname{Re}\lambda<\lambda_u,$ and $\lambda_u$ is strictly dominant.
\end{proof}

For the order-theoretic construction below, spectral dominance must be accompanied by positivity of the corresponding direction. Solving the eigenvalue relations at $\lambda_u$ and normalizing the first component to one gives the eigenvector
\begin{equation}\nonumber
q=
\begin{pmatrix}
1\\[1mm]
\dfrac{1-y_-}{\lambda_u+x_-+\varepsilon}
\end{pmatrix}.
\end{equation}
Since $0<y_-<1$ and $\lambda_u+x_-+\varepsilon>0$, we have $q\gg0$. The associated eigenfunction in $\calC$ is
\begin{equation}\nonumber
\chi(\theta)=e^{\lambda_u\theta}q,
\qquad \theta\in[-\tau,0].
\end{equation}
Because the exponential factor is positive, $\chi(\theta)\gg0$ throughout the delay interval. Thus, the dominant unstable direction lies in the interior of the positive cone of $\calC$.

\begin{remark}
Strict dominance of $\lambda_u$ should not be confused with uniqueness of the unstable spectrum. Lemma~\ref{lem:dominant-positive-root} places every other characteristic root strictly to the left of $\lambda_u$, but some of these roots may still lie in the open right half-plane, particularly for large delays. The spectral gap is precisely what allows us to isolate the one-dimensional eigenspace generated by $\chi$ and construct the strong unstable manifold used below. Our argument therefore selects the two nonoscillatory branches associated with the positive dominant mode, but it neither excludes additional heteroclinic connections associated with other unstable modes nor asserts that such connections must be monotone.
\end{remark}

% =============================================================================
\section{Existence and uniqueness of heteroclinic connections issuing from \texorpdfstring{$P_-$}{P-}}
\label{sec:heteroclinics}
% =============================================================================
For $0<\varepsilon<1/3$, we first construct two monotone heteroclinic connections issuing from $P_-$ for every $\tau\geq0$: a componentwise nondecreasing connection to $P_+$ and a componentwise nonincreasing connection to $P_0$. We then identify an explicit delay threshold $\tau_0(\varepsilon)$ such that, for $0\leq\tau<\tau_0(\varepsilon)$, these connections exhaust all nonconstant complete solutions converging to $P_-$ as $t\to-\infty$, up to time translation. The argument begins with the local strong unstable manifold associated with the dominant characteristic root at $P_-$.

\subsection{The local strong unstable manifold}

To construct the local strong unstable manifold associated with $\lambda_u$, we apply the leading unstable manifold theorem of~\cite[Appendix~I, Theorem~I.4]{KrisztinWaltherWu1999} to a fixed-time map of the semiflow. The spectral gap established in the previous section allows us to isolate the one-dimensional eigenspace associated with $\lambda_u$, even when additional unstable characteristic roots are present. A closely related $\gamma$-unstable construction is used by Baker and Röst in \cite[proof of Theorem~4.4]{BakerRost2020}.

The following lemma describes this manifold and the backward decay of its trajectories. In the next subsection, we extend its two local branches to heteroclinic connections using the order-preserving property established in Proposition~\ref{prop:order-preserving} and the comparison theory for cooperative delay equations; see \cite[Chapter~5]{Smith1995}.

\begin{lemma}[Local strong unstable manifold]\label{lem:strong-unstable-manifold}
Let $0<\varepsilon<1/3$ and $\tau\geq0$, and let $\Sigma_-$ denote the characteristic spectrum of the linearization of \eqref{eq:model} at $\widehat{P_-}$. There exists a real number $\gamma$ such that
\[
\max\left\{0,\,\frac{\lambda_u}{2},\,\sup\bigl\{\Re\lambda:\lambda\in\Sigma_-,\ \lambda\neq\lambda_u\bigr\}\right\}<\gamma<\lambda_u.
\]
The spectral subspace associated with the part of $\Sigma_-$ in the half-plane $\{\Re\lambda>\gamma\}$ is therefore one-dimensional and satisfies
\[
E^{uu}=\operatorname{span}\{\chi\}.
\]

There exist a complementary spectral subspace $Q\subset\calC$, a neighborhood $N\subset E^{uu}$ of the origin, and a $C^1$ map $w:N\to Q$ satisfying
\[
\calC=E^{uu}\oplus Q,\qquad w(0)=0,\qquad Dw(0)=0,
\]
such that the local strong unstable manifold of $\widehat{P_-}$ associated with $\lambda_u$ is
\begin{equation}\label{eq:Wuu-graph}
W^{uu}_{\mathrm{loc}}(\widehat{P_-})=\bigl\{\widehat{P_-}+\xi+w(\xi):\xi\in N\bigr\}.
\end{equation}
Writing $\xi=c\chi$, we obtain the equivalent parametrization
\[
W^{uu}_{\mathrm{loc}}(\widehat{P_-})=\bigl\{\widehat{P_-}+c\chi+w(c\chi):c\chi\in N\bigr\}.
\]
Since $Dw(0)=0$, the tangent space at the equilibrium is
\[
T_{\widehat{P_-}}W^{uu}_{\mathrm{loc}}(\widehat{P_-})=\operatorname{span}\{\chi\}.
\]
Every point $\phi\in W^{uu}_{\mathrm{loc}}(\widehat{P_-})\setminus\{\widehat{P_-}\}$ is the history at time zero of a nonconstant solution $z(t)$ defined on $(-\infty,0]$ with $z_0=\phi$. As $t\to-\infty$, its history segments converge to $\widehat{P_-}$ in $\calC$. More precisely,
\begin{equation}
\label{eq:backward-weighted-decay}
e^{-\gamma t}\left\|z_t-\widehat{P_-}\right\|_{\calC}\longrightarrow0\quad\text{as}\quad t\to-\infty.
\end{equation}
Moreover, $z_t\in W^{uu}_{\mathrm{loc}}(\widehat{P_-})$ for all sufficiently negative $t$.
\end{lemma}

\begin{proof}
By Lemma~\ref{lem:dominant-positive-root}, $\lambda_u$ is a simple characteristic root and every other characteristic root has strictly smaller real part. Characteristic roots of a retarded equation are isolated and only finitely many lie in any right half-plane. Consequently,
\[
\alpha_*:= \sup\bigl\{\Re\lambda:\lambda\in\Sigma_-,\ \lambda\neq\lambda_u\bigr\}<\lambda_u.
\]
Since $\lambda_u>0$, we may choose $\gamma$ such that
\[
\max\left\{0,\alpha_*,\frac{\lambda_u}{2}\right\}<\gamma<\lambda_u.
\]
Then $\lambda_u$ is the only characteristic root in the half-plane $\{\Re\lambda>\gamma\}$. Since it is simple, the corresponding real spectral subspace is one-dimensional and is given by
\[
E^{uu}=\operatorname{span}\{\chi\}.
\]

Let $\Phi$ denote the local semiflow generated by \eqref{eq:model} on $\calC$. Fix $T>\tau$ and consider the time-$T$ map $\mathcal P(\phi)=\Phi(T,\phi)$, defined on a neighborhood of its fixed point $\widehat{P_-}$. Translating this fixed point to the origin gives
\[
\widetilde{\mathcal P}(u)=\Phi\bigl(T,\widehat{P_-}+u\bigr)-\widehat{P_-}.
\]
Since $G$ is $C^1$, the map $\widetilde{\mathcal P}$ is $C^1$ near the origin and satisfies $\widetilde{\mathcal P}(0)=0$.

By the spectral mapping theorem for the linearized solution operator, the nonzero spectral values of $D\widetilde{\mathcal P}(0)$ are $e^{\lambda T}$ with $\lambda\in\Sigma_-.$ Set $\beta=e^{\gamma T}>1.$ By the choice of $\gamma,$ the only spectral value outside of the circle $|\mu|=\beta$ is $e^{\lambda_uT}$, and the corresponding spectral subspace is
\[
E^{uu}=\operatorname{span}\{\chi\}.
\]

Let $\Pi^{uu}$ denote the corresponding spectral projection and set
\[
Q=(I-\Pi^{uu})\calC.
\]
Then
\[
\calC=E^{uu}\oplus Q.
\]
Moreover, one can choose constants $a$ and $b$ such that
\[
\max\{1,e^{\alpha_*T}\}<a<\beta<b<e^{\lambda_uT},
\]
so that
\[
\sigma\left(D\widetilde{\mathcal P}(0)|_Q\right)\subset\{\mu\in\mathbb C:|\mu|<a\},
\]
whereas
\[
\sigma\left(D\widetilde{\mathcal P}(0)|_{E^{uu}}\right)=\{e^{\lambda_uT}\}\subset\{\mu\in\mathbb C:|\mu|>b\}.
\]

Applying the local leading unstable manifold theorem to $\widetilde{\mathcal P}$ with the spectral cut $\beta,$ we obtain a neighborhood $N\subset E^{uu}$ of the origin and a $C^1$ map $w:N\to Q,$ with $w(0)=0$ and $Dw(0)=0$, such that the local $\beta$-unstable set is the graph
\[
\{\xi+w(\xi):\xi\in N\};
\]
see~\cite[Appendix~I, Theorem~I.4]{KrisztinWaltherWu1999}. A one-dimensional application of the same theorem to the eigenspace associated with a dominant real characteristic root is given in~\cite[Chapter~4]{KrisztinWaltherWu1999}.

Translating back to $\widehat{P_-}$ gives~\eqref{eq:Wuu-graph}. Since $Dw(0)=0$, the tangent space at the
equilibrium is
\[
\begin{aligned}
T_{\widehat{P_-}}W^{uu}_{\mathrm{loc}}(\widehat{P_-})
&=\{\xi+Dw(0)\xi:\xi\in E^{uu}\}\\
&=E^{uu}=\operatorname{span}\{\chi\}.
\end{aligned}
\]

The characterization of the local $\beta$-unstable set provides, for each $\phi\in W^{uu}_{\mathrm{loc}}(\widehat{P_-})$, a backward trajectory $(\phi_n)_{n\leq0}$ of $\mathcal P$ satisfying
\[
\phi_0=\phi,\qquad \mathcal P(\phi_{n-1})=\phi_n.
\]
The weighted deviations $\beta^{-n}(\phi_n-\widehat{P_-})$ remain in the neighborhood of the origin supplied by the theorem and satisfy
\[
\beta^{-n}\left\|\phi_n-\widehat{P_-}\right\|_{\calC}\to0\quad\text{as}\quad n\to-\infty.
\]
Concatenating the corresponding solution segments gives a solution
$z(t)$ on $(-\infty,0]$ whose history segments satisfy
\[
z_{nT}=\phi_n,\qquad n\leq0.
\]

To pass from the discrete backward trajectory to continuous time, we use the local Lipschitz dependence of solutions on their initial histories. Since $G$ is $C^1$, there exists a constant $C>0$ such that
\[
\left\|\Phi(s,\psi)-\widehat{P_-}\right\|_{\calC}\leq C\left\|\psi-\widehat{P_-}\right\|_{\calC},\qquad 0\leq s\leq T,
\]
for $\psi$ sufficiently close to $\widehat{P_-}$. Writing $t=nT+s$, with $0\leq s<T$, and using $\beta=e^{\gamma T}$, we obtain
\[
e^{-\gamma t}\left\|z_t-\widehat{P_-}\right\|_{\calC} \leq Ce^{-\gamma s}\beta^{-n}\left\|\phi_n-\widehat{P_-}\right\|_{\calC} \longrightarrow0\quad\text{as}\quad n\to-\infty.
\]
The convergence is uniform for $0\leq s<T$, which proves \eqref{eq:backward-weighted-decay}.

It remains to verify that $z_t$ belongs to the local strong unstable manifold for all sufficiently negative $t$. By \eqref{eq:backward-weighted-decay},
\[
\sup_{n\leq0}\beta^{-n}\left\|z_{t+nT}-\widehat{P_-}\right\|_{\calC}
\leq e^{\gamma t}\sup_{r\leq t}e^{-\gamma r}\left\|z_r-\widehat{P_-}\right\|_{\calC}
\longrightarrow0
\quad\text{as}\quad t\to-\infty.
\]
Thus, for all sufficiently negative $t$, the backward trajectory $(z_{t+nT})_{n\leq0}$ of $\mathcal P$ has weighted deviations that remain in the neighborhood defining the local $\beta$-unstable set. For each such fixed $t$, these deviations also converge to zero as $n\to-\infty$, again by \eqref{eq:backward-weighted-decay}. The characterization of the local $\beta$-unstable set therefore gives $z_t\in W^{uu}_{\mathrm{loc}}(\widehat{P_-})$, as required.
\end{proof}

\subsection{Existence and monotonicity of the two connections.}
Having constructed the local strong unstable manifold, we now follow its two branches forward in time. The order-preserving semiflow allows us to compare each resulting solution with its positive time translates and thereby establish monotonicity. Boundedness in the invariant square then yields convergence, and the ordering of the equilibria identifies the two terminal states.

\begin{theorem}[Existence of both heteroclinic connections]
\label{thm:two-heteroclinics}
Let $0<\varepsilon<1/3$ and $\tau\geq0$. System \eqref{eq:model} has two nonconstant complete solutions $z^+(t)$ and $z^-(t)$ satisfying
\begin{equation}\label{eq:upward-connection}
\lim_{t\to-\infty}z^+_t=\widehat{P_-},
\qquad
\lim_{t\to+\infty}z^+_t=\widehat{P_+},
\end{equation}
and
\begin{equation}\label{eq:downward-connection}
\lim_{t\to-\infty}z^-_t=\widehat{P_-},
\qquad
\lim_{t\to+\infty}z^-_t=\widehat{P_0},
\end{equation}
in the norm of $\calC$. Moreover, $z^+$ is componentwise nondecreasing and $z^-$ is componentwise nonincreasing. In particular,
\[
P_-\leq z^+(t)\leq P_+,
\qquad
P_0\leq z^-(t)\leq P_-,
\qquad t\in\R.
\]
\end{theorem}

\begin{proof}
Let
\[
\Psi(c)=\widehat{P_-}+c\chi+w(c\chi),
\]
for $c$ sufficiently close to zero. Since $\chi$ is strictly positive on $[-\tau,0]$, there exists $m>0$ such that
\[
\chi_i(\theta)\geq m,\quad\theta\in[-\tau,0],\quad i=1,2.
\]
Moreover, $Dw(0)=0$ and $Dw$ is continuous. Hence, after reducing the domain of $\Psi$ if necessary, we may assume that
\[
\left\|Dw(c\chi)[\chi]\right\|_{\calC}<\frac{m}{2}
\]
for all sufficiently small $|c|$. Therefore,
\[
\Psi'(c)=\chi+Dw(c\chi)[\chi]
\]
is strictly positive componentwise. It follows that the local parametrization $\Psi$ is strictly order preserving:
\[
c_1<c_2
\quad\Longrightarrow\quad
\Psi(c_1)<\Psi(c_2).
\]
In particular, there exists $c_*>0$ such that
\[
\Psi(c)>\widehat{P_-}
\quad\text{for}\quad0<c<c_*,
\]
whereas
\[
\Psi(-c)<\widehat{P_-}
\quad\text{for}\quad 0<c<c_*.
\]
Since $P_-$ belongs to the interior of $[0,1]^2$, we may decrease $c_*$ so that both histories take values in the interior of $[0,1]^2$.

Choose one point on each local branch, and let $z^+$ and $z^-$ be the corresponding backward solutions furnished by Lemma~\ref{lem:strong-unstable-manifold}, with the chosen histories at time zero. Their histories converge to $\widehat{P_-}$ as $t\to-\infty$. Since $P_-$ lies in the interior of $[0,1]^2$, both histories belong to $\calC_{[0,1]^2}$ for all sufficiently negative times. Positive invariance, forward uniqueness, and Proposition~\ref{prop:wellposed} therefore give complete extensions satisfying
\[
z^\pm_t\in\calC_{[0,1]^2},\qquad t\in\R.
\]

For all sufficiently negative $t$, the histories lie on the local strong unstable manifold and can be written as
\[
z^\pm_t=\Psi(c^\pm(t)),
\]
where the coordinates $c^\pm(t)$ are continuous and converge to zero as $t\to-\infty$. Their signs are determined by the choice of the histories at time zero. Indeed, if $c^+(t)\leq0$ at such a time, the order preservation of $\Psi$ gives $z^+_t\leq\widehat{P_-}$. Proposition~\ref{prop:order-preserving} would then imply $z^+_0\leq\widehat{P_-}$, contradicting the choice of $z^+_0$ on the upper branch. Similarly, $c^-(t)\geq0$ would imply $z^-_0\geq\widehat{P_-}$, contradicting its choice on the lower branch. Thus,
\[
c^+(t)>0,\qquad c^-(t)<0
\]
for all sufficiently negative $t$, and consequently
\[
z^+_t>\widehat{P_-},\qquad z^-_t<\widehat{P_-}.
\]
Comparison with the constant solution $\widehat{P_-}$ propagates the corresponding weak inequalities forward, giving
\begin{equation}
\label{eq:branch-order}
z^+_t\geq\widehat{P_-},\qquad z^-_t\leq\widehat{P_-},\qquad t\in\R.
\end{equation}

We now compare each solution with its positive time translates. Fix $h>0$. The continuity of $c^\pm$, their signs, and their convergence to zero imply that their ranges on sufficiently negative half-lines contain one-sided intervals adjacent to zero. We may therefore restrict the parameter interval so that every sufficiently small nonzero $c$ is attained along the corresponding solution at a time for which the entire ensuing interval of length $h$ remains in the local strong unstable manifold. Hence $\Phi(s,\Psi(c))$ belongs to this manifold for $0\leq s\leq h$ and all sufficiently small $|c|$.

Since $\Psi$ is a $C^1$ parametrization, the time-$h$ map induces a scalar $C^1$ map $g_h$ near zero satisfying
\[
\Phi(h,\Psi(c))=\Psi(g_h(c)),\qquad g_h(0)=0.
\]
Using $\Psi'(0)=\chi$ and
\[
D_\phi\Phi(h,\widehat{P_-})\chi=e^{\lambda_u h}\chi,
\]
we differentiate at $c=0$ to obtain $g_h'(0)=e^{\lambda_u h}>1$. Consequently,
\[
g_h(c)-c=\bigl(e^{\lambda_u h}-1\bigr)c+o(c)\qquad\text{as }c\to0.
\]

For the upper branch, $c^+(t)>0$ and $c^+(t)\to0$ as $t\to-\infty,$ so
\[
c^+(t+h)=g_h(c^+(t))>c^+(t).
\]
for all sufficiently negative $t$. The strict order preservation of $\Psi$ then gives
\[
z^+_{t+h}=\Psi(c^+(t+h))>\Psi(c^+(t))=z^+_t.
\]
Applying Proposition~\ref{prop:order-preserving} to the complete solutions $s\mapsto z^+(s+h)$ and $s\mapsto z^+(s)$ yields
\[
z^+_{t+h}\geq z^+_t,\qquad t\in\R.
\]
Evaluating at $\theta=0,$ we obtain $z^+(t+h)\geq z^+(t)$ for every $t\in\R$. Since $h>0$ was arbitrary, $z^+$ is componentwise nondecreasing.

For the lower branch, $c^-(t)<0$ for sufficiently negative $t$, and thus
\[
c^-(t+h)=g_h(c^-(t))<c^-(t).
\]
The same argument gives
\[
z^-_{t+h}\leq z^-_t,\qquad t\in\R,
\]
and hence $z^-$ is componentwise nonincreasing.

Both solutions remain in $[0,1]^2$. Their componentwise monotonicity therefore implies the existence of limits
\[
\ell^+=\lim_{t\to+\infty}z^+(t),\qquad\ell^-=\lim_{t\to+\infty}z^-(t).
\]
Since the delay is finite and the components are monotone,
\[
z^\pm_t\longrightarrow\widehat{\ell^\pm}
\quad\text{in }\calC
\]
as $t\to+\infty$. In particular,
\[
z^\pm(t-\tau)\longrightarrow\ell^\pm.
\]
The differential equation then gives
\[
(z^\pm)'(t)\longrightarrow G(\widehat{\ell^\pm}).
\]
Since $z^\pm(t)$ converges and its derivative has a limit, this derivative
limit must be zero. Hence
\[
G(\widehat{\ell^\pm})=0,
\]
so both $\ell^+$ and $\ell^-$ are equilibria.

For some $t_0$, the upper branch satisfies $z^+(t_0)>P_-.$ Its monotonicity therefore gives
\[
\ell^+\geq z^+(t_0)>P_-.
\]
By the equilibrium classification in Section~\ref{sec:basic} and the ordering established in Observation~\ref{obs:equilibrium-order}, the only possible limit is $P_+$. Hence,
$\ell^+=P_+.$
Similarly, for some $t_1$,
\[
z^-(t_1)<P_-,
\]
and monotonicity gives
\[
\ell^-\leq z^-(t_1)<P_-.
\]
The only equilibrium in $[0,1]^2$ below $P_-$ is $P_0$. Hence, $\ell^-=P_0.$
This proves \eqref{eq:upward-connection} and \eqref{eq:downward-connection}. The asserted bounds follow immediately from the monotonicity and the limiting equilibria.
\end{proof}
\begin{remark}
The two connected components of $W^{uu}_{\mathrm{loc}}(\widehat{P_-})\setminus\{\widehat{P_-}\}$ form the local branches of the heteroclinic orbits constructed above. The induced dynamics on each branch is one-dimensional and has no equilibrium, so changing the initial point amounts to a translation of time. Theorem~\ref{thm:two-heteroclinics} thus identifies the two heteroclinic orbits carried by the strong unstable manifold. It does not exclude additional, possibly oscillatory, connections associated with other unstable spectral modes. The next subsection addresses uniqueness among all nonconstant complete solutions issuing from $P_-$.
\end{remark}

\subsection{A spectral threshold for uniqueness.}\label{sec:uniqueness}
Theorem~\ref{thm:two-heteroclinics} identifies two monotone complete orbits issuing from $P_-$ along the one-dimensional strong unstable manifold associated with the strictly dominant root $\lambda_u$. For arbitrary delays, however, Lemma~\ref{lem:dominant-positive-root} does not exclude additional characteristic roots in the open right half-plane. We now identify an explicit delay threshold below which these additional unstable roots are absent. Under this restriction, the full unstable manifold at $\widehat{P_-}$ is one-dimensional and locally coincides with the strong unstable manifold constructed in Lemma~\ref{lem:strong-unstable-manifold}. In the next subsection, we use this fact to classify all nonconstant complete solutions issuing from $P_-$, without assuming monotonicity.

To make the dependence on the delay explicit, we write the characteristic function from Section~\ref{sec:spectrum} as
\begin{equation}\label{eq:char-minus-tau}
\Delta_-(\lambda,\tau)=(\lambda+a_-)(\lambda+b_-)-\varepsilon^2e^{-\lambda\tau},
\end{equation}
where, as before, $a_-=x_-y_-$ and $b_-=x_-+\varepsilon.$ Recall that
\begin{equation}
\label{eq:ab-minus-identity}
a_-b_-=x_-^2<\varepsilon^2.
\end{equation}

Define
\begin{equation}\label{eq:omega-star}
\omega_*=\sqrt{\frac{\sqrt{(a_-^2-b_-^2)^2+4\varepsilon^4}-(a_-^2+b_-^2)}{2}}
\end{equation}
and
\begin{equation}\label{eq:tau-zero}
\tau_0(\varepsilon)=\frac{2\pi-\arctan\left(\dfrac{\omega_*}{a_-}\right)-\arctan\left(\dfrac{\omega_*}{b_-}\right)}{\omega_*}.
\end{equation}
Both quantities depend only on $\varepsilon$. As shown below, $\omega_*$ is the only possible positive frequency of a purely imaginary characteristic root, and $\tau_0(\varepsilon)$ is the smallest delay at which such roots occur.

We denote by $E^u(P_-)$ the real unstable spectral subspace of the linearization at $\widehat{P_-}$.

\begin{lemma}[Uniqueness of the unstable characteristic root]
\label{lem:unique-unstable-root}
Let $0<\varepsilon<1/3$ and $0\leq\tau<\tau_0(\varepsilon).$
If $\Sigma_-(\tau)$ denotes the characteristic spectrum of the linearization of \eqref{eq:model} at $\widehat{P_-}$, then
\begin{equation}\label{eq:unique-right-half-plane-root}
\Sigma_-(\tau)\cap\{\lambda\in\C:\operatorname{Re}\lambda\geq0\}=\{\lambda_u(\tau)\}.
\end{equation}
In particular, $\lambda_u(\tau)$ is the only unstable characteristic root, it is algebraically simple, and
\[
\dim E^u(P_-)=1.
\]
\end{lemma}

\begin{proof}
We first obtain a uniform bound on the characteristic roots in the closed right half-plane, then determine the delays admitting purely imaginary roots, and finally count the unstable roots by continuation from $\tau=0$.

\medskip
\noindent
\textit{Step 1: localization of the roots in the closed right half-plane.}
Let $\lambda=\alpha+i\beta$ be a characteristic root with $\alpha\geq0$. Taking absolute values in \eqref{eq:char-minus-tau} gives
\begin{equation}\label{eq:right-root-modulus} 
|\lambda+a_-|\,|\lambda+b_-|=\varepsilon^2e^{-\alpha\tau}\leq\varepsilon^2.
\end{equation}
Since $a_-,b_->0$ and $\alpha\geq0$,
\[
|\lambda+a_-|^2=|\lambda|^2+a_-^2+2a_-\alpha>|\lambda|^2
\]
and, similarly,$|\lambda+b_-|^2>|\lambda|^2.$ Consequently,
\[
|\lambda|^2<|\lambda+a_-|\,|\lambda+b_-|\leq\varepsilon^2,
\]
and therefore
\begin{equation}\label{eq:right-half-plane-bound}
\operatorname{Re}\lambda\geq0,\quad\Delta_-(\lambda,\tau)=0\quad\Longrightarrow\quad|\lambda|<\varepsilon.
\end{equation}

\medskip
\noindent
\textit{Step 2: purely imaginary characteristic roots.}
Since
\[
\Delta_-(0,\tau)=a_-b_- -\varepsilon^2=x_-^2-\varepsilon^2<0,
\]
zero is never a characteristic root. Suppose that $\lambda=i\omega$, where $\omega>0$. Taking absolute values in~\eqref{eq:char-minus-tau} yields
\[
(a_-^2+\omega^2)(b_-^2+\omega^2)=\varepsilon^4.
\]
Equivalently, $r=\omega^2$ must satisfy
\begin{equation}\label{eq:imaginary-frequency-polynomial}
r^2+(a_-^2+b_-^2)r+a_-^2b_-^2-\varepsilon^4=0.
\end{equation}
By \eqref{eq:ab-minus-identity}, the constant term in~\eqref{eq:imaginary-frequency-polynomial} is negative. Hence this equation has exactly one positive root, namely
\[
r_*=\frac{\sqrt{(a_-^2-b_-^2)^2+4\varepsilon^4}-(a_-^2+b_-^2)}{2}.
\]
Thus every nonzero purely imaginary characteristic root is of the form $\lambda=\pm i\omega_*,$ where $\omega_*=\sqrt{r_*}$ is given by \eqref{eq:omega-star}.

It remains to determine the corresponding values of the delay. For $\lambda=i\omega_*$, equation~\eqref{eq:char-minus-tau} becomes
\[
(a_-+i\omega_*)(b_-+i\omega_*)=\varepsilon^2e^{-i\omega_*\tau}.
\]
Because $a_-,b_-,\omega_*>0$, the argument of the left-hand side is
\[
\arctan\left(\frac{\omega_*}{a_-}\right)+\arctan\left(\frac{\omega_*}{b_-}\right).
\]
Therefore,
\[
\omega_*\tau+\arctan\left(\frac{\omega_*}{a_-}\right)+\arctan\left(\frac{\omega_*}{b_-}\right)=2\pi n
\]
for some integer $n\geq1$. Hence the purely imaginary roots occur precisely at the delays
\begin{equation} \label{eq:imaginary-crossing-delays}
\tau_k=\frac{2\pi(k+1)-\arctan\left(\dfrac{\omega_*}{a_-}\right)-\arctan\left(\dfrac{\omega_*}{b_-}\right)}{\omega_*},\qquad k\geq0.
\end{equation}
The smallest of these values is $\tau_0(\varepsilon)$ in~\eqref{eq:tau-zero}. It follows that
\begin{equation}\label{eq:no-imaginary-roots}
\Sigma_-(\tau)\cap i\R=\varnothing,\qquad0\leq\tau<\tau_0(\varepsilon).
\end{equation}

\medskip
\noindent
\textit{Step 3: constancy of the number of roots in the right half-plane.}
Consider the bounded open half-disk
\[
\Omega=\left\{\lambda\in\C:\operatorname{Re}\lambda>0,\ |\lambda|<\varepsilon\right\}.
\]
Fix
\[
0\leq\overline\tau<\tau_0(\varepsilon).
\]
For every $\tau\in[0,\overline\tau]$, estimate~\eqref{eq:right-half-plane-bound} excludes characteristic roots from the semicircular part of $\partial\Omega$, while \eqref{eq:no-imaginary-roots} excludes them from the boundary segment on the imaginary axis. Hence,
\[
\Delta_-(\lambda,\tau)\neq0,
\qquad
(\lambda,\tau)\in\partial\Omega\times[0,\overline\tau].
\]

Since $\Delta_-(\cdot,\tau)$ is entire, the argument principle gives the number of its zeros in $\Omega$, counted with algebraic multiplicity, as
\[
N(\tau)=\frac{1}{2\pi i}\int_{\partial\Omega}\frac{\partial_\lambda\Delta_-(\lambda,\tau)}{\Delta_-(\lambda,\tau)}\,d\lambda,
\]
where $\partial\Omega$ is positively oriented. Equivalently, $N(\tau)$ is the Brouwer degree of $\Delta_-(\cdot,\tau)$ on $\Omega$ with respect to the origin. Since $\Delta_-$ does not vanish on $\partial\Omega\times[0,\overline\tau]$, homotopy invariance yields
\[
N(\tau)=N(0),
\qquad
0\leq\tau\leq\overline\tau.
\]

At $\tau=0$, the characteristic equation is the quadratic equation
\[
\lambda^2+(a_-+b_-)\lambda+a_-b_- -\varepsilon^2=0.
\]
Its constant term is negative by \eqref{eq:ab-minus-identity}; hence it has exactly one positive root and one negative root. The positive root is $\lambda_u(0)$, and \eqref{eq:right-half-plane-bound} shows that it belongs to $\Omega$. Consequently, $N(0)=1,$ and hence
\[
N(\tau)=1,
\qquad
0\leq\tau\leq\overline\tau.
\]

Since $\overline\tau<\tau_0(\varepsilon)$ was arbitrary, $\Delta_-(\cdot,\tau)$ has exactly one zero in $\Omega$, counted with multiplicity, for every $0\leq\tau<\tau_0(\varepsilon)$. By Lemma~\ref{lem:dominant-positive-root}, this zero is the simple positive root $\lambda_u(\tau)$. Together with \eqref{eq:right-half-plane-bound} and \eqref{eq:no-imaginary-roots}, this proves \eqref{eq:unique-right-half-plane-root}. Finally, the real unstable spectral subspace is generated by the eigenfunction
\[
\chi(\theta)=e^{\lambda_u(\tau)\theta}q,
\]
so $\dim E^u(P_-)=1$.
\end{proof}

\begin{remark}\label{rem:numerical-tau-zero}
A numerical minimization of \eqref{eq:tau-zero} over $0<\varepsilon<1/3$ gives
\[
\min_{0<\varepsilon<1/3}\tau_0(\varepsilon)\approx26.8838962,
\]
with the minimum attained numerically near $\varepsilon\approx0.274974.$
This numerical observation is not used in the proof. For each fixed $0<\varepsilon<1/3$, Lemma~\ref{lem:unique-unstable-root} establishes the spectral conclusion on the parameter-dependent interval
\[
0\leq\tau<\tau_0(\varepsilon).
\]
The next subsection uses this conclusion to prove uniqueness of the heteroclinic connections.
\end{remark}

%\edcom[inline]{Pregunta para pensar: esta restricción dada por el primer retardo con raíces imaginarias $\tau_0(\varepsilon)$ tiene implicaciones en el contexto biológico?. Las dos conexiones construidas siguen existiendo para todos los retardos, pero, para $\tau\geq\tau_0(\varepsilon)$ existirán otras conecciones heteroclínicas?}

\subsection{Uniqueness and classification of the connections}
\label{subsec:uniqueness-classification}

We next relate the spectral conclusion of
Lemma~\ref{lem:unique-unstable-root} to the strong unstable manifold used in
the existence proof. Let
$W_{\mathrm{loc}}^u(\widehat{P_-})$ denote the full local unstable manifold,
namely, the local invariant manifold associated with all characteristic
roots in the open right half-plane.

\begin{lemma}[Coincidence of the local unstable manifolds]
\label{lem:local-unstable-manifolds-coincide}
Let $0<\varepsilon<1/3$ and
$0\leq\tau<\tau_0(\varepsilon)$. After reducing the neighborhoods in their
definitions if necessary,
\begin{equation}
\label{eq:local-unstable-manifolds-coincide}
W_{\mathrm{loc}}^u(\widehat{P_-})
=
W_{\mathrm{loc}}^{uu}(\widehat{P_-}).
\end{equation}
Both manifolds are one-dimensional and tangent at $\widehat{P_-}$ to
$\operatorname{span}\{\chi\}$.
\end{lemma}

\begin{proof}
Fix $T>\tau$ and consider the time-$T$ map
\[
\mathcal P(\phi)=\Phi(T,\phi)
\]
used in the proof of Lemma~\ref{lem:strong-unstable-manifold}. By the
spectral mapping theorem, the spectral values of
$D\mathcal P(\widehat{P_-})$ outside the closed unit disk correspond to the
characteristic roots with positive real part. By
Lemma~\ref{lem:unique-unstable-root}, the only such root is the simple real
root $\lambda_u(\tau)$. Therefore, the full unstable spectral subspace is
\[
E^u(P_-)=\operatorname{span}\{\chi\}.
\]
Applying the local unstable-manifold theorem to $\mathcal P$ with spectral
cut at the unit circle produces a one-dimensional $C^1$ local unstable
manifold $W_{\mathrm{loc}}^u(\widehat{P_-})$ satisfying
\[
T_{\widehat{P_-}}
W_{\mathrm{loc}}^u(\widehat{P_-})
=
\operatorname{span}\{\chi\}.
\]

Lemma~\ref{lem:strong-unstable-manifold} gives the one-dimensional strong
unstable manifold
$W_{\mathrm{loc}}^{uu}(\widehat{P_-})$, with
\[
T_{\widehat{P_-}}
W_{\mathrm{loc}}^{uu}(\widehat{P_-})
=
\operatorname{span}\{\chi\}.
\]
The weighted backward convergence in
\eqref{eq:backward-weighted-decay} implies that every point of the strong
unstable manifold sufficiently close to $\widehat{P_-}$ belongs to the full
local unstable set. Hence, after an initial restriction of the
neighborhoods,
\[
W_{\mathrm{loc}}^{uu}(\widehat{P_-})
\subset
W_{\mathrm{loc}}^u(\widehat{P_-}).
\]

Consider the inclusion map between these two one-dimensional $C^1$
manifolds. Its differential at $\widehat{P_-}$ is the identity map on their
common tangent space $\operatorname{span}\{\chi\}$. The inverse function
theorem for manifolds therefore implies that this inclusion maps a
neighborhood of $\widehat{P_-}$ in
$W_{\mathrm{loc}}^{uu}(\widehat{P_-})$ diffeomorphically onto an open
neighborhood of $\widehat{P_-}$ in
$W_{\mathrm{loc}}^u(\widehat{P_-})$. Reducing both local neighborhoods to
these sets gives \eqref{eq:local-unstable-manifolds-coincide}.
\end{proof}

We can now prove uniqueness among all complete solutions issuing from
$P_-$. Notice that no monotonicity assumption is imposed on the competing
solution.

\begin{theorem}[Uniqueness of the complete orbits issuing from \(P_-\)]
\label{thm:uniqueness-heteroclinics}
Let $0<\varepsilon<1/3$ and
$0\leq\tau<\tau_0(\varepsilon)$. Let $z:\R\to\R^2$ be a nonconstant complete
solution of \eqref{eq:model} such that
\begin{equation}
\label{eq:backward-limit-arbitrary-solution}
z_t\longrightarrow\widehat{P_-}
\qquad\text{in }\calC\text{ as }t\to-\infty.
\end{equation}
Then there exists $s\in\R$ such that either
\[
z(t)=z^+(t+s)
\qquad\text{for every }t\in\R,
\]
or
\[
z(t)=z^-(t+s)
\qquad\text{for every }t\in\R,
\]
where $z^+$ and $z^-$ are the heteroclinic solutions furnished by
Theorem~\ref{thm:two-heteroclinics}. Thus, modulo time translation, these
are the only two nonconstant complete solutions issuing from $P_-$.
\end{theorem}

\begin{proof}
By the local characterization of the full unstable manifold,
\eqref{eq:backward-limit-arbitrary-solution} implies that
\[
z_t\in W_{\mathrm{loc}}^u(\widehat{P_-})
\]
for all sufficiently negative $t$. By
Lemma~\ref{lem:local-unstable-manifolds-coincide}, after reducing the local
neighborhood if necessary,
\[
z_t\in W_{\mathrm{loc}}^{uu}(\widehat{P_-})
\]
for all sufficiently negative $t$.

We retain the parametrization used in the proof of
Theorem~\ref{thm:two-heteroclinics}:
\begin{equation}
\label{eq:Psi-uniqueness}
\Psi(c)
=
\widehat{P_-}+c\chi+w(c\chi).
\end{equation}
After reducing its parameter interval, $\Psi$ is a $C^1$ coordinate and is
strictly order preserving. In particular,
\begin{equation}
\label{eq:Psi-branch-sign}
c>0
\quad\Longrightarrow\quad
\Psi(c)>\widehat{P_-},
\qquad
c<0
\quad\Longrightarrow\quad
\Psi(c)<\widehat{P_-}.
\end{equation}

Fix the same time $T>\tau$ as above. Whenever $c$ is sufficiently close to
zero and $\mathcal P(\Psi(c))$ remains in the local manifold, define
\begin{equation}
\label{eq:reduced-time-map}
g_T(c)
=
\Psi^{-1}\bigl(\mathcal P(\Psi(c))\bigr).
\end{equation}
As established in the proof of
Theorem~\ref{thm:two-heteroclinics},
\[
g_T(0)=0,
\qquad
g_T'(0)=e^{\lambda_u(\tau)T}>1.
\]
By continuity of $g_T'$, the parameter interval can be reduced so that
\[
g_T'(c)>1
\]
throughout that interval. In particular, $g_T$ is strictly increasing and
hence injective.

For all sufficiently negative $t$, write
\[
z_t=\Psi(c(t)).
\]
The function $c(t)$ is continuous and satisfies $c(t)\to0$ as
$t\to-\infty$. Since the restriction of the time-$T$ map to the local
unstable manifold is injective, a nonconstant complete orbit cannot meet
$\widehat{P_-}$. Indeed, if $c(t_0)=0$, injectivity of $g_T$ would imply
successively that
\[
c(t_0-nT)=0,
\qquad n\geq1,
\]
as long as the histories remain in the local manifold. Forward uniqueness
from arbitrarily negative such histories would then imply
$z_t=\widehat{P_-}$ for every $t$, contrary to the hypothesis. Thus $c(t)$
has a constant sign for all sufficiently negative $t$.

We first consider the case $c(t)>0$. For the upper heteroclinic obtained in
Theorem~\ref{thm:two-heteroclinics}, write
\[
z^+_s=\Psi(c^+(s))
\]
for all sufficiently negative $s$. The function $c^+(s)$ is continuous,
positive, and tends to zero as $s\to-\infty$. Moreover, the monotonicity of
$z^+$ proved in Theorem~\ref{thm:two-heteroclinics}, together with the
injectivity and order preservation of $\Psi$, implies that $c^+(s)$ is
strictly increasing while the orbit remains in the local manifold. Indeed,
equality at two distinct times would make a positive time translate of the
solution coincide with the solution itself from that time onward, which is
incompatible with its distinct limits $P_-$ and $P_+$. Consequently, if
$s_+$ is fixed sufficiently far to the left, the range of $c^+$ on
$(-\infty,s_+]$ is
\[
(0,c^+(s_+)].
\]

Since $c(t)\to0$ as $t\to-\infty$, we can choose $t_0$ so negative that
\[
0<c(t_0)<c^+(s_+).
\]
The intermediate value theorem gives a unique $s_0\leq s_+$ such that
\[
c(t_0)=c^+(s_0).
\]
Therefore,
\[
z_{t_0}=z^+_{s_0}.
\]
Forward uniqueness gives
\[
z(t)=z^+(t+s_0-t_0)
\qquad\text{for }t\geq t_0.
\]

It remains to verify equality for earlier times, since a retarded semiflow
need not be globally invertible. For every $n\geq1$, the histories at
$t_0-nT$ and $s_0-nT$ remain in the local unstable manifold. Their
coordinates satisfy
\[
g_T^n(c(t_0-nT))
=
c(t_0)
=
c^+(s_0)
=
g_T^n(c^+(s_0-nT)).
\]
Because $g_T$ is injective, so is $g_T^n$, and hence
\[
c(t_0-nT)=c^+(s_0-nT).
\]
Thus
\[
z_{t_0-nT}=z^+_{s_0-nT}
\]
after applying the same time translation. Forward uniqueness from these
arbitrarily negative histories proves
\[
z(t)=z^+(t+s_0-t_0)
\qquad\text{for every }t\in\R.
\]

If $c(t)<0$ for sufficiently negative $t$, the same argument is applied to
the lower branch. Its local coordinate $c^-(s)$ is negative, tends to zero
as $s\to-\infty$, and is strictly decreasing as time increases while the
orbit remains in the local manifold. Hence every sufficiently small
negative parameter value is attained exactly once by $c^-$, and the
injectivity argument for $g_T$ gives
\[
z(t)=z^-(t+s)
\qquad\text{for every }t\in\R
\]
for some $s\in\R$. This completes the proof.
\end{proof}

\begin{corollary}[Complete classification of the heteroclinic connections]
\label{cor:complete-heteroclinic-classification}
Let $0<\varepsilon<1/3$ and
$0\leq\tau<\tau_0(\varepsilon)$. The only nonconstant heteroclinic
connections between the equilibria $P_0$, $P_-$, and $P_+$ are
\[
P_-\longrightarrow P_+,
\qquad
P_-\longrightarrow P_0.
\]
Each of these connections is unique up to time translation.
\end{corollary}

\begin{proof}
Theorem~\ref{thm:two-heteroclinics} gives the existence of the two indicated
connections, and Theorem~\ref{thm:uniqueness-heteroclinics} proves their
uniqueness up to translation among all complete solutions issuing from
$P_-$.

At $P_0$, the characteristic equation is
\[
(\lambda+\varepsilon)^2=0,
\]
whereas Proposition~\ref{prop:pplus-stable} shows that every characteristic
root at $P_+$ has negative real part. Thus the unstable spectral subspaces
of both $P_0$ and $P_+$ are trivial. Their local unstable manifolds
therefore consist only of the corresponding constant histories. Any
complete solution converging to either equilibrium as $t\to-\infty$ must
eventually belong to this local unstable manifold and hence must be
constant. Consequently, no nonconstant heteroclinic connection can issue
from $P_0$ or $P_+$.

Finally, every nonconstant complete solution issuing from $P_-$ is, by
Theorem~\ref{thm:uniqueness-heteroclinics}, a translate of $z^+$ or $z^-$,
whose forward limits are respectively $P_+$ and $P_0$. This excludes every
other heteroclinic or homoclinic connection among the three equilibria.
\end{proof}

\begin{remark}
\label{rem:scope-uniqueness-threshold}
The restriction $\tau<\tau_0(\varepsilon)$ is used only to identify the full
unstable space of $P_-$ with the one-dimensional space generated by
$\chi$. The existence and monotonicity of the two distinguished
heteroclinics remain valid for every $\tau\geq0$ by
Theorem~\ref{thm:two-heteroclinics}. When
$\tau\geq\tau_0(\varepsilon)$, the present argument does not assert that
additional heteroclinic connections exist; it only ceases to exclude them.
In contrast, for $0\leq\tau<\tau_0(\varepsilon)$,
Theorem~\ref{thm:uniqueness-heteroclinics} also excludes nonmonotone or
oscillatory competitors, since no monotonicity hypothesis is imposed on the
complete solution $z$.
\end{remark}

% =============================================================================
\section{Principal-mode asymptotics by a bilateral Laplace transform}
\label{sec:asymptotics}
% =============================================================================
The preceding section established the two heteroclinic connections and their limits. We now look more closely at how each branch approaches $P_-$ as $t\to-\infty$. The leading unstable manifold identifies their common direction; for the approximation developed later, we also need the coefficient of that principal mode and its first nonlinear correction. To obtain these terms, we adapt the bilateral Laplace-transform argument of \cite[Lemma~28]{GomezTrofimchuk2011} to the matrix-valued characteristic resolvent of our two-component delay system.

The two connections depart from $P_-$ in opposite directions. We place them in a common orientation by measuring the upper branch above $P_-$ and the lower branch below it. For the connection to $P_+$, define
\begin{equation}
\label{eq:upper-transform}
u^+(t)=z^+(t)-P_-,
\qquad
K^+=P_+-P_-.
\end{equation}
For the connection to $P_0$, define instead
\begin{equation}
\label{eq:lower-transform}
u^-(t)=P_--z^-(t),
\qquad
K^-=P_-.
\end{equation}
Because $z^+$ is componentwise nondecreasing and $z^-$ is componentwise nonincreasing, both transformed profiles are componentwise nondecreasing. In the notation $\sigma\in\{+,-\}$, they satisfy
\[
u^\sigma(-\infty)=0,
\qquad
u^\sigma(+\infty)=K^\sigma.
\]
The corresponding equations retain the distinction between the two branches:
\begin{equation}
\label{eq:translated-plus}
(u^+)'(t)=F^+(u^+_t),
\qquad
F^+(\phi)=G(\widehat{P_-}+\phi),
\end{equation}
and
\begin{equation}
\label{eq:translated-minus}
(u^-)'(t)=F^-(u^-_t),
\qquad
F^-(\phi)=-G(\widehat{P_-}-\phi).
\end{equation}
Their linearizations at the zero history, however, are the same. To make this common structure explicit, retain the coefficients at $P_-$:
\[
a_-=x_-y_-,
\qquad
b_-=x_-+\varepsilon,
\qquad
k_-=x_-(1-x_-),
\qquad
m_-=1-y_-.
\]
The equilibrium identities give $k_-m_-=\varepsilon^2$. Writing $u=(p,v)^{\mathsf T}$, we can express either transformed equation as
\begin{equation}
\label{eq:linear-forced-system}
u'(t)=A_0u(t)+A_1u(t-\tau)+N^\sigma(u_t),
\end{equation}
where the matrices shared by both branches are
\[
A_0=
\begin{pmatrix}
-a_-&0\\
m_-&-b_-
\end{pmatrix},
\qquad
A_1=
\begin{pmatrix}
0&k_-\\
0&0
\end{pmatrix}.
\]
The branch dependence is contained in the nonlinear remainders. For the upper branch,
\begin{align}
N^+_1(u_t)
&=-y_-p(t)^2+(1-2x_-)p(t)v(t-\tau)
-p(t)^2v(t-\tau),
\label{eq:Nplus-explicit}\\
N^+_2(u_t)&=-p(t)v(t),
\nonumber
\end{align}
whereas for the lower branch,
\begin{align}
N^-_1(u_t)
&=y_-p(t)^2-(1-2x_-)p(t)v(t-\tau)
-p(t)^2v(t-\tau),
\label{eq:Nminus-explicit}\\
N^-_2(u_t)&=p(t)v(t).
\nonumber
\end{align}
Both remainders vanish to second order at the origin, and their quadratic parts have opposite signs. This difference will determine the first nonlinear correction for each branch.

The common linear part has characteristic matrix
\begin{equation}
\label{eq:characteristic-matrix-upper}
\mathscr M(z)
=
\begin{pmatrix}
z+a_-&-k_-e^{-z\tau}\\[1mm]
-m_-&z+b_-
\end{pmatrix},
\end{equation}
whose determinant recovers the characteristic function studied in Section~\ref{sec:spectrum}:
\[
\det\mathscr M(z)
=(z+a_-)(z+b_-)-\varepsilon^2e^{-z\tau}
=\Delta_-(z).
\]
Thus the dominant root $\lambda_u$ governs the approach of both transformed profiles to zero as $t\to-\infty$. We first record the matrix bilateral Laplace expansion that will allow us to extract its contribution and the next term.

\begin{lemma}[Matrix bilateral Laplace expansion]
\label{lem:matrix-bilateral-laplace}
Let $U,F\in C^1(\R,\R^2)$ satisfy
\begin{equation}
\label{eq:abstract-forced-system}
U'(t)=A_0U(t)+A_1U(t-\tau)+F(t),
\qquad t\in\R,
\end{equation}
where $A_0,A_1$ are constant real matrices. Suppose that, for some $0<b<c$,
\[
U(t),U'(t)=o(e^{bt}),
\qquad
F(t),F'(t)=o(e^{ct})
\qquad (t\to-\infty),
\]
and that $U,U',F,F'$ are bounded on $[0,\infty)$. Define
\[
\mathscr D(z)=zI-A_0-A_1e^{-z\tau},
\qquad
\widetilde F(z)=\int_{\R}e^{-zt}F(t)\,dt.
\]
Let $0<\delta<b<\eta<c$, and assume that $\det\mathscr D$ has no zeros on the lines $\Re z=\delta$ and $\Re z=\eta$. Then, as $t\to-\infty$,
\begin{equation}
\label{eq:matrix-residue-expansion}
U(t)
=
-\sum_{\substack{\lambda:\ \det\mathscr D(\lambda)=0\\
\delta<\Re\lambda<\eta}}
\operatorname*{Res}_{z=\lambda}
\left(
e^{zt}\mathscr D(z)^{-1}\widetilde F(z)
\right)
+e^{\eta t}o(1).
\end{equation}
The sum is finite, and a zero at which
$\mathscr D(z)^{-1}\widetilde F(z)$ is removable contributes nothing.
\end{lemma}

\begin{proof}
Write $\widetilde U$ for the bilateral transform of $U$. The assumptions at $-\infty$, together with boundedness at $+\infty$, ensure that $\widetilde U$ is analytic for $0<\Re z<b$ and $\widetilde F$ for $0<\Re z<c$. In the smaller strip, the boundary terms vanish when we transform $U'$, while a change of variables gives
\[
\int_{\R}e^{-zt}U(t-\tau)\,dt
=e^{-z\tau}\widetilde U(z).
\]
Transforming \eqref{eq:abstract-forced-system} therefore yields
\[
\mathscr D(z)\widetilde U(z)=\widetilde F(z),
\qquad 0<\Re z<b.
\]
Consequently,
\[
H(z)=\mathscr D(z)^{-1}\widetilde F(z)
\]
is meromorphic in $0<\Re z<c$ and agrees with the analytic function $\widetilde U$ wherever both are defined. Any apparent pole of $H$ in $0<\Re z<b$ is therefore removable.

We next establish the decay needed to move the inversion contour. On every closed vertical substrip of $0<\Re z<c$, the weighted function $F'$ is integrable, uniformly in $\Re z$. Integration by parts gives
\[
\widetilde F(z)
=\frac{1}{z}\int_{\R}e^{-zt}F'(t)\,dt
=O(|z|^{-1})
\qquad (|\Im z|\to\infty).
\]
On the same substrip, $A_0+A_1e^{-z\tau}$ is uniformly bounded. Since
\[
\mathscr D(z)
=z\left(I-z^{-1}(A_0+A_1e^{-z\tau})\right),
\]
it follows that $\mathscr D(z)^{-1}=O(|z|^{-1})$ for sufficiently large $|\Im z|$, uniformly across the substrip. Thus $H(z)=O(|z|^{-2})$ there. In particular, only finitely many zeros of $\det\mathscr D$ lie between the two chosen vertical lines, and $H$ is integrable on each line.

We may now invert on the line $\Re z=\delta$:
\[
U(t)=\frac{1}{2\pi i}
\int_{\delta-i\infty}^{\delta+i\infty}e^{zt}H(z)\,dz.
\]
Shift this contour to $\Re z=\eta$. The uniform $O(|z|^{-2})$ bound makes the horizontal sides of the intervening rectangles vanish as their height tends to infinity. With both vertical integrals oriented upward, moving the contour to the right contributes the negative of the enclosed residues. Hence
\[
U(t)
=-\sum_{\substack{\lambda:\ \det\mathscr D(\lambda)=0\\
\delta<\Re\lambda<\eta}}
\operatorname*{Res}_{z=\lambda}\bigl(e^{zt}H(z)\bigr)
+\frac{1}{2\pi i}
\int_{\eta-i\infty}^{\eta+i\infty}e^{zt}H(z)\,dz.
\]
Finally, the remaining integral equals
\[
\frac{e^{\eta t}}{2\pi}
\int_{\R}e^{i\omega t}H(\eta+i\omega)\,d\omega.
\]
Since $H(\eta+i\cdot)\in L^1(\R)$, the Riemann--Lebesgue lemma makes this term $e^{\eta t}o(1)$ as $t\to-\infty$, proving \eqref{eq:matrix-residue-expansion}. This is the matrix counterpart of the contour argument in \cite[Lemma~28]{GomezTrofimchuk2011}.
\end{proof}

Recall the normalized positive eigenvector at $P_-$,
\[
q=\begin{pmatrix}1\\ d\end{pmatrix},
\qquad
d=\frac{1-y_-}{\lambda_u+x_-+\varepsilon}>0,
\qquad
\mathscr M(\lambda_u)q=0.
\]
To determine the first correction to this mode, insert $e^{\lambda_ut}q$ into the nonlinear terms in~\eqref{eq:linear-forced-system}. Their quadratic coefficients are
\begin{equation}\nonumber
n^+=
\begin{pmatrix}
(1-2x_-)de^{-\lambda_u\tau}-y_-\\[1mm]
-d
\end{pmatrix},
\qquad
n^-=
\begin{pmatrix}
y_--(1-2x_-)de^{-\lambda_u\tau}\\[1mm]
d
\end{pmatrix}.
\end{equation}
The factor $e^{-\lambda_u\tau}$ comes from the delayed second component of the mode. In particular, $n^-=-n^+$. The strict increase of $\Delta_-$ on $[0,\infty)$, established in the proof of Lemma~\ref{lem:dominant-positive-root}, gives $\Delta_-(2\lambda_u)>0$. We may therefore define
\begin{equation}
\label{eq:asymptotic-second-vectors}
r_{\mathrm{as}}^\sigma
=\mathscr M(2\lambda_u)^{-1}n^\sigma,
\qquad \sigma\in\{+,-\}.
\end{equation}
These vectors satisfy $r_{\mathrm{as}}^-=-r_{\mathrm{as}}^+$.
\begin{theorem}[Two-term asymptotics of both heteroclinic branches]
\label{thm:principal-mode-asymptotics}
For each $\sigma\in\{+,-\}$ there exists $c_\sigma>0$ such that
\begin{equation}
\label{eq:two-term-asymptotic}
u^\sigma(t)
=c_\sigma e^{\lambda_ut}q
+c_\sigma^2e^{2\lambda_ut}r_{\mathrm{as}}^\sigma
+o(e^{2\lambda_ut})
\quad\text{as}\quad t\to-\infty.
\end{equation}
Consequently,
\begin{align*}
z^+(t)
&=P_-+c_+e^{\lambda_ut}q
+c_+^2e^{2\lambda_ut}r_{\mathrm{as}}^+
+o(e^{2\lambda_ut}),\\
z^-(t)
&=P_--c_-e^{\lambda_ut}q
-c_-^2e^{2\lambda_ut}r_{\mathrm{as}}^-
+o(e^{2\lambda_ut}).
\end{align*}
The constants $c_\sigma$ reflect the choice of time origin: replacing
$u^\sigma(t)$ by $u^\sigma(t+a)$ replaces $c_\sigma$ by
$c_\sigma e^{\lambda_ua}$.
\end{theorem}

\begin{proof}
Fix $\sigma\in\{+,-\}$, and let
\[
\alpha_*=
\sup\{\Re\lambda:\lambda\in\Sigma_-,\ \lambda\neq\lambda_u\}.
\]
Choose the spectral cut in Lemma~\ref{lem:strong-unstable-manifold} so that
\[
\max\left\{0,\alpha_*,\frac{\lambda_u}{2}\right\}
<\gamma<\lambda_u.
\]
The strong unstable manifold estimate, followed by
\eqref{eq:linear-forced-system}, gives
\[
u^\sigma(t),\ (u^\sigma)'(t)=o(e^{\gamma t})
\qquad (t\to-\infty).
\]
Because $N^\sigma$ has no constant or linear part, these bounds also give
\[
N^\sigma(u^\sigma_t),\
\frac{d}{dt}N^\sigma(u^\sigma_t)
=o(e^{2\gamma t})
\qquad (t\to-\infty).
\]
The functions involved, together with their first derivatives, are bounded on $[0,\infty)$, since the connection is bounded and the transformed equations have polynomial nonlinearities. Thus Lemma~\ref{lem:matrix-bilateral-laplace} applies with $b=\gamma$ and $c=2\gamma$.

Choose $\eta_1$ with $\lambda_u<\eta_1<2\gamma$. In the initial transform strip $0<\Re z<\gamma$, every apparent pole of the resolvent transform is removable. Between $\gamma$ and $\eta_1$, spectral dominance leaves only the simple root $\lambda_u$. The contour shift therefore yields
\begin{equation}
\label{eq:first-asymptotic-with-remainder}
u^\sigma(t)
=C_\sigma e^{\lambda_ut}+e^{\eta_1t}o(1),
\qquad t\to-\infty,
\end{equation}
where
\[
C_\sigma
=-\operatorname*{Res}_{z=\lambda_u}
\left(
\mathscr M(z)^{-1}
\widetilde{N^\sigma(u^\sigma_\cdot)}(z)
\right).
\]
Multiplying the Laurent expansion of the resolvent transform by $\mathscr M(z)$ shows that the residue lies in $\ker\mathscr M(\lambda_u)=\operatorname{span}\{q\}$; hence $C_\sigma=c_\sigma q$ for some real $c_\sigma$.

We next show that this coefficient cannot vanish. If $c_\sigma=0$, then \eqref{eq:first-asymptotic-with-remainder} gives $u^\sigma(t)=o(e^{\eta_1t})$. The same estimate holds for its history norm, $\|u^\sigma_t\|_{\calC}=o(e^{\eta_1t})$, because the delay interval is fixed. On the local strong unstable manifold, write the history of the original branch at time $nT$ as
\[
z^\sigma_{nT}=\widehat{P_-}+\xi_n\chi+w(\xi_n\chi),
\qquad n\ll0.
\]
For the time-$T$ map, this coordinate obeys
\[
\xi_{n+1}=g_T(\xi_n),
\qquad
g_T(\xi)=e^{\lambda_uT}\xi+o(\xi).
\]
Since the branch is nonconstant, $\xi_n\neq0$ sufficiently far backward. Taking logarithms of the successive ratios and averaging gives
\[
\lim_{N\to\infty}\frac1N\log|\xi_{-N}|=-\lambda_uT.
\]
The graph is tangent to $\chi$, so $\|z^\sigma_{-NT}-\widehat{P_-}\|_{\calC}$ is comparable with $|\xi_{-N}|$. But this norm equals $\|u^\sigma_{-NT}\|_{\calC}$, whose supposed decay rate $o(e^{-\eta_1NT})$ is faster than $e^{-\lambda_uNT}$. This contradiction proves $c_\sigma\neq0$.
Finally, $u^\sigma(t)\gg0$ for sufficiently negative $t$, while $q\gg0$; thus $c_\sigma>0$. In particular,
\begin{equation}
\label{eq:principal-mode-asymptotic}
u^\sigma(t)=c_\sigma e^{\lambda_ut}q+o(e^{\lambda_ut}).
\end{equation}

It remains to identify the next term. Since $\eta_1<2\gamma$,
\eqref{eq:linear-forced-system} and
\eqref{eq:first-asymptotic-with-remainder} also imply
\[
(u^\sigma)'(t)
=c_\sigma\lambda_u e^{\lambda_ut}q+e^{\eta_1t}o(1).
\]
Expanding the explicit nonlinearities in
\eqref{eq:Nplus-explicit}--\eqref{eq:Nminus-explicit}, we may choose any
\[
2\lambda_u<\rho<
\min\{\lambda_u+\eta_1,3\lambda_u\}
\]
and obtain
\begin{equation}
\label{eq:nonlinear-second-expansion}
N^\sigma(u^\sigma_t)
=c_\sigma^2e^{2\lambda_ut}n^\sigma+o(e^{\rho t}),
\qquad t\to-\infty.
\end{equation}
Differentiating gives the corresponding estimate
\[
\frac{d}{dt}N^\sigma(u^\sigma_t)
=2\lambda_uc_\sigma^2e^{2\lambda_ut}n^\sigma+o(e^{\rho t}).
\]

Let $\vartheta\in C^\infty(\R,[0,1])$ equal $1$ on $(-\infty,0]$ and
$0$ on $[1,\infty)$, and set
\[
W^\sigma(t)
=u^\sigma(t)
-c_\sigma e^{\lambda_ut}q\,\vartheta(t)
-c_\sigma^2e^{2\lambda_ut}r_{\mathrm{as}}^\sigma\,\vartheta(t).
\]
The two subtracted modes satisfy
\[
\mathscr M(\lambda_u)q=0,
\qquad
\mathscr M(2\lambda_u)r_{\mathrm{as}}^\sigma=n^\sigma.
\]
Consequently, $W^\sigma$ solves
\[
(W^\sigma)'(t)
=A_0W^\sigma(t)+A_1W^\sigma(t-\tau)+F_2^\sigma(t).
\]
For $t\leq0$, the forcing is precisely
$F_2^\sigma(t)=N^\sigma(u^\sigma_t)
-c_\sigma^2e^{2\lambda_ut}n^\sigma$; the additional terms caused by
the cutoff have compact support. Hence
\[
F_2^\sigma(t),\ (F_2^\sigma)'(t)=o(e^{\rho t})
\qquad (t\to-\infty).
\]
Moreover, \eqref{eq:first-asymptotic-with-remainder} and
$\eta_1<2\lambda_u$ give
\[
W^\sigma(t),(W^\sigma)'(t)=o(e^{\eta_1t})
\qquad (t\to-\infty).
\]
All four functions are bounded on $[0,\infty)$. We may therefore apply Lemma~\ref{lem:matrix-bilateral-laplace} again, now with $b=\eta_1$ and $c=\rho$. Choose $2\lambda_u<\eta_2<\rho$. Every pole to the left of $\eta_1$ is removable in the initial transform strip, and there are no characteristic roots between $\eta_1$ and $\eta_2$, because $\eta_1>\lambda_u$. No residue remains after the second contour shift, so
\[
W^\sigma(t)=e^{\eta_2t}o(1)=o(e^{2\lambda_ut})
\qquad (t\to-\infty).
\]
This proves \eqref{eq:two-term-asymptotic}. The transformation rule for $c_\sigma$ follows by replacing $t$ with $t+a$ in its leading term.
\end{proof}

\begin{remark}
The vectors $r_{\mathrm{as}}^\sigma$ are the quadratic coefficients in the backward asymptotic expansions and describe the local curvature of the two strong unstable branches near $P_-$. They should be distinguished from the strictly positive vectors $r^\sigma$ used later to construct upper solutions. Those auxiliary vectors are chosen sufficiently large to satisfy the required residual inequalities and need not coincide with the asymptotic coefficients.
\end{remark}

% =============================================================================
\section{A first-order monotone iteration for approximation}
\label{sec:iteration}
% =============================================================================
The existence results give us two monotone connections. We now turn to their approximation, using a first-order, vector-valued version of the upper--lower solution method of Wu and Zou~\cite{WuZou2001}. In their second-order delayed-wave problem the iteration is built from a bilateral Green kernel; here, variation of constants for the RFDE leads naturally to a one-sided integral operator.

An upper solution will be locally absolutely continuous, with its differential inequality holding almost everywhere. This regularity permits the corners in the explicit profiles constructed below and supports the first-order comparison argument. The distinction matters: the erratum \cite{WuZouErratum2008} explains why piecewise smoothness alone, without appropriate jump conditions, is insufficient for comparison in the second-order setting.

We use the increasing transformed profiles $u^\sigma$, terminal vectors $K^\sigma$, and functionals $F^\sigma$ from Section~\ref{sec:asymptotics}, where $\sigma\in\{+,-\}$. Their histories belong to the order intervals
\[
\calI^\sigma=
\bigl\{\phi\in\calC:
0\leq\phi(\theta)\leq K^\sigma
\text{ for every }\theta\in[-\tau,0]\bigr\}.
\]
The corresponding class of entire monotone profiles is
\begin{equation}
\label{eq:profile-set}
\Gamma^\sigma=\left\{
\begin{array}{l|l}
u\in C(\R,\R^2)
& 0\leq u(t)\leq K^\sigma,\quad
u\text{ is componentwise nondecreasing},
\\[1mm]
& \displaystyle\lim_{t\to-\infty}u(t)=0,
\quad \displaystyle\lim_{t\to+\infty}u(t)=K^\sigma
\end{array}
\right\}.
\end{equation}

\begin{remark}[Vector order used in the iteration]
\label{rem:vector-order}
Throughout this section, order is componentwise. Every profile, upper solution, and iterate is an $\R^2$-valued function,
\[
u(t)=
\begin{pmatrix}
u_1(t)\\
u_2(t)
\end{pmatrix},
\]
and, for $u,v\in\R^2$,
\[
u\leq v
\quad\Longleftrightarrow\quad u_i\leq v_i,
\qquad i=1,2.
\]
The same convention applies pointwise to histories: for $\phi,\psi\in\calC$,
\[\phi\leq\psi
\quad\Longleftrightarrow\quad\phi_i(\theta)\leq\psi_i(\theta),
\qquad i=1,2,
\quad \theta\in[-\tau,0].
\]
This is the partial order induced by the positive cone of $\R^2$. In the original variables, the connections lie in $[P_-,P_+]$ and $[P_0,P_-]$, both contained in $[0,1]^2$. The transformations \eqref{eq:upper-transform}--\eqref{eq:lower-transform} carry these rectangles to $[0,K^+]$ and $[0,K^-]$, respectively.
\end{remark}

\subsection{The compensated functional and its integral operator}

The transformed fields have nonnegative cross-component dependence, but their dependence on the current value of each component need not be monotone. A simple diagonal compensation removes this obstruction and gives the order-preserving functional on which the iteration rests.

\begin{lemma}
\label{lem:compensated-monotonicity}
Set
\[
\beta=1+\varepsilon,
\qquad
B=\beta I_2,
\]
and, for $\sigma\in\{+,-\}$, define
\begin{equation}
\label{eq:compensated-functional}
H^\sigma(\phi)=F^\sigma(\phi)+B\phi(0),
\qquad \phi\in\calI^\sigma.
\end{equation}
Then $H^\sigma$ is order preserving on $\calI^\sigma$.
\end{lemma}

\begin{proof}
The histories in either transformed order interval correspond to original states in $[0,1]^2$. There, the cross-component derivatives of $G$ are nonnegative:
\[
\frac{\partial G_1}{\partial y(t-\tau)}=x(t)(1-x(t))\geq0,
\qquad
\frac{\partial G_2}{\partial x(t)}=1-y(t)\geq0.
\]
The derivatives with respect to the corresponding current components satisfy
\[
\begin{aligned}
\frac{\partial G_1}{\partial x(t)}
&=y(t-\tau)(1-2x(t))-\varepsilon\geq-(1+\varepsilon),\\
\frac{\partial G_2}{\partial y(t)}
&=-x(t)-\varepsilon\geq-(1+\varepsilon).
\end{aligned}
\]
Thus the added term $B\phi(0)$ makes the diagonal derivatives nonnegative without changing the signs of the cross-component derivatives. For $F^+$, translation by $P_-$ preserves these signs. For $F^-(\phi)=-G(\widehat{P_-}-\phi)$, the outer and inner minus signs cancel upon differentiation, so the same bounds apply. Since the functionals depend only on current and delayed evaluations, their nonnegative derivatives imply that $H^\sigma$ preserves the history order on $\calI^\sigma$.
\end{proof}

With this compensation, the transformed equation takes the form
\[
u'(t)+Bu(t)=H^\sigma(u_t).
\]
For $u\in\Gamma^\sigma$, define the associated variation-of-constants operator by
\begin{equation}
\label{eq:integral-operator}
(\calA^\sigma u)(t)
=
\int_{-\infty}^{t}e^{-B(t-s)}H^\sigma(u_s)\,ds.
\end{equation}
The exponential kernel is integrable, so the formula is well defined for every profile in $\Gamma^\sigma$.

\begin{lemma}
\label{lem:operator-profile}
For each $\sigma\in\{+,-\}$, the operator $\calA^\sigma$ is order preserving and maps $\Gamma^\sigma$ into itself. A profile $u\in\Gamma^\sigma$ solves $u'=F^\sigma(u_t)$ if and only if $u=\calA^\sigma u$.
\end{lemma}

\begin{proof}
The kernel $e^{-B(t-s)}$ is diagonal with positive entries for $s\leq t$. Lemma~\ref{lem:compensated-monotonicity} therefore makes $\calA^\sigma$ order preserving. Moreover, each history $u_s$ lies in $\calI^\sigma$, and the constant histories satisfy
\[
H^\sigma(\widehat 0)=0,
\qquad
H^\sigma(\widehat{K^\sigma})=BK^\sigma.
\]
It follows that $0\leq H^\sigma(u_s)\leq BK^\sigma$ and, after integration, $0\leq(\calA^\sigma u)(t)\leq K^\sigma$.

To see that $\calA^\sigma u$ is nondecreasing, fix $h>0$. Since $u_{s+h}\geq u_s$, shifting the integration variable in \eqref{eq:integral-operator} gives
\[
(\calA^\sigma u)(t+h)-(\calA^\sigma u)(t)
=
\int_{-\infty}^{t}e^{-B(t-s)}
\bigl[H^\sigma(u_{s+h})-H^\sigma(u_s)\bigr]\,ds
\geq0.
\]
Finally, write the integral with $r=t-s$. As $t\to-\infty$ or $t\to+\infty$, the histories $u_{t-r}$ converge to $\widehat 0$ or $\widehat{K^\sigma}$ for each fixed $r\geq0$. The bound $0\leq H^\sigma(u_{t-r})\leq BK^\sigma$ allows dominated convergence, yielding the respective limits $0$ and $K^\sigma$. Continuity follows from the integral formula, so $\calA^\sigma u\in\Gamma^\sigma$.

If $u=\calA^\sigma u$, differentiation of \eqref{eq:integral-operator} gives
\[
u'(t)=-Bu(t)+H^\sigma(u_t)=F^\sigma(u_t).
\]
Conversely, a solution satisfies the variation-of-constants identity
\[
u(t)=e^{-B(t-a)}u(a)
+\int_a^t e^{-B(t-s)}H^\sigma(u_s)\,ds,
\qquad a<t.
\]
Because $u\in\Gamma^\sigma$ is bounded and $\beta>0$, the first term vanishes as $a\to-\infty$. Passing to that limit gives $u=\calA^\sigma u$.
\end{proof}

\subsection{Upper solutions and descending iteration}

The order-preserving operator $\calA^\sigma$ provides the mechanism for iteration. An upper solution determines its direction: the first iterate lies below it, and each subsequent iterate remains an upper solution. We use local absolute continuity so that this argument also applies to the piecewise profiles constructed later.

\begin{definition}
\label{def:upper-solution}
Fix $\sigma\in\{+,-\}$. A profile $\overline u\in\Gamma^\sigma$ is an \emph{upper solution} of
\[
u'(t)=F^\sigma(u_t)
\]
if it is locally absolutely continuous and satisfies
\begin{equation}
\label{eq:upper-solution-inequality}
\overline u'(t)\geq F^\sigma(\overline u_t)
\end{equation}
componentwise for almost every $t\in\R$. A lower solution satisfies the reversed inequality.
\end{definition}

The derivative need not exist at the corners of a piecewise profile. Local absolute continuity ensures that the inequality can still be integrated across them, which is all the argument requires.

\begin{lemma}
\label{lem:upper-mapped-below}
If $\overline u\in\Gamma^\sigma$ is an upper solution, then
\[
\calA^\sigma\overline u\leq\overline u.
\]
Moreover, $\calA^\sigma\overline u$ is itself an upper solution.
\end{lemma}

\begin{proof}
The upper-solution inequality is equivalent to
\[
\overline u'(t)+B\overline u(t)\geq H^\sigma(\overline u_t)
\]
for almost every $t$. Variation of constants from $a<t$ therefore gives
\[
\overline u(t)\geq e^{-B(t-a)}\overline u(a)+\int_a^t e^{-B(t-s)}H^\sigma(\overline u_s)\,ds.
\]
Because $\overline u$ is bounded and $B=\beta I_2$ with $\beta>0$, the boundary term tends to zero as $a\to-\infty$. Hence $\overline u\geq\calA^\sigma\overline u$. Now set $v=\calA^\sigma\overline u$. Since $v\leq\overline u$ and $H^\sigma$ preserves order,
\[
v'(t)=-Bv(t)+H^\sigma(\overline u_t)\geq-Bv(t)+H^\sigma(v_t)=F^\sigma(v_t).
\]
Thus $v$ is again an upper solution.
\end{proof}

We will also need to compare an upper solution with an exact trajectory whose initial history lies below it. The integral proof makes the comparison valid even when $\tau=0$.

\begin{lemma}[Comparison with an upper solution]
\label{lem:solution-upper-comparison}
Fix $\sigma\in\{+,-\}$. Let $v$ solve
\[
v'(t)=F^\sigma(v_t),\qquad t\geq0,
\]
and let $\overline u$ be an upper solution in the sense of Definition~\ref{def:upper-solution}. If $v_t,\overline u_t\in\calI^\sigma$ for all $t\geq0$ and $v_0\leq\overline u_0$, then
\[
v_t\leq\overline u_t,\qquad t\geq0.
\]
\end{lemma}

\begin{proof}
Variation of constants for $v$ and the integrated upper-solution inequality give, for each component,
\[
v_i(t)-\overline u_i(t)\leq e^{-\beta t}\bigl(v_i(0)-\overline u_i(0)\bigr)+\int_0^t e^{-\beta(t-s)}\bigl[H_i^\sigma(v_s)-H_i^\sigma(\overline u_s)\bigr]\,ds.
\]
The first term is nonpositive. Let $v_s\wedge\overline u_s$ denote the componentwise minimum of the two histories. Monotonicity of $H^\sigma$ gives $H^\sigma(v_s\wedge\overline u_s)\leq H^\sigma(\overline u_s)$. Because $H^\sigma$ is polynomial in finitely many current and delayed evaluations, it is Lipschitz on $\calI^\sigma$. Hence there is a constant $L>0$ such that
\[
\begin{aligned}
H_i^\sigma(v_s)-H_i^\sigma(\overline u_s)
&\leq H_i^\sigma(v_s)-H_i^\sigma(v_s\wedge\overline u_s)\\
&\leq L\sup_{\theta\in[-\tau,0]}
\bigl\|(v(s+\theta)-\overline u(s+\theta))_+\bigr\|_\infty.
\end{aligned}
\]
Define
\[
M(t)=\sup_{-\tau\leq r\leq t}\bigl\|(v(r)-\overline u(r))_+\bigr\|_\infty.
\]
The ordering of the initial histories gives $M(0)=0$. Taking positive parts in the first estimate, using $e^{-\beta(t-s)}\leq1$, and then taking the supremum up to time $t$ yields
\[
M(t)\leq L\int_0^t M(s)\,ds,\qquad t\geq0.
\]
Gronwall's inequality implies $M(t)=0$ for all $t\geq0$, proving the claim. The same reasoning accommodates corners of $\overline u$ because its differential inequality holds almost everywhere.
\end{proof}

The first lemma makes the iterates descend. The comparison lemma will later propagate an ordering from initial histories through the delayed dynamics. To obtain a convergent enclosure on the whole line, we also place a translate of the exact heteroclinic below the initial upper solution; this ordering will be verified for explicit profiles in the next subsections.

\begin{theorem}[First-order one-sided monotone iteration]
\label{thm:one-sided-iteration}
Fix $\sigma\in\{+,-\}$ and let $u_*^\sigma\in\Gamma^\sigma$ be the heteroclinic profile furnished by Theorem~\ref{thm:two-heteroclinics} after the transformation \eqref{eq:upper-transform} or \eqref{eq:lower-transform}. Suppose that an upper solution $\overline u^\sigma\in\Gamma^\sigma$ and a shift $a\in\R$ satisfy
\begin{equation}
\label{eq:upper-orders-translate}
u_*^\sigma(t+a)\leq\overline u^\sigma(t),\qquad t\in\R.
\end{equation}
Starting from $u_0^\sigma=\overline u^\sigma$, define
\begin{equation}
\label{eq:monotone-iterates}
u_{n+1}^\sigma=\calA^\sigma u_n^\sigma,\qquad n\geq0.
\end{equation}
Then every $u_n^\sigma$ belongs to $\Gamma^\sigma$ and is an upper solution, and
\begin{equation}
\label{eq:iteration-order}
u_*^\sigma(\cdot+a)\leq\cdots\leq u_{n+1}^\sigma\leq u_n^\sigma\leq\cdots\leq u_0^\sigma.
\end{equation}
The sequence converges locally uniformly to a fixed point $u_\infty^\sigma\in\Gamma^\sigma$ of $\calA^\sigma$. This fixed point is a monotone heteroclinic profile of the transformed system.
\end{theorem}

\begin{proof}
The initial profile is an upper solution. Lemma~\ref{lem:upper-mapped-below} gives $u_1^\sigma\leq u_0^\sigma$ and shows that $u_1^\sigma$ is again an upper solution. Repeating this argument and using order preservation of $\calA^\sigma$ yields $u_{n+1}^\sigma\leq u_n^\sigma$ for every $n$. Lemma~\ref{lem:operator-profile} keeps all iterates in $\Gamma^\sigma$.

The shifted exact profile is a fixed point of $\calA^\sigma$. Its initial ordering below $u_0^\sigma$, followed by order preservation, gives
\[
u_*^\sigma(\cdot+a)=\calA^\sigma u_*^\sigma(\cdot+a)\leq\calA^\sigma u_n^\sigma=u_{n+1}^\sigma,
\]
for every $n$. This establishes \eqref{eq:iteration-order} and, in particular, the pointwise existence of $u_\infty^\sigma$.

We next pass from the pointwise limit to the equation. The iterates take values in $[0,K^\sigma]$, while $H^\sigma$ is bounded on $\calI^\sigma$. Thus
\[
(u_{n+1}^\sigma)'(t)=-Bu_{n+1}^\sigma(t)+H^\sigma((u_n^\sigma)_t)
\]
gives a Lipschitz bound independent of $n$. By Arzel\`a--Ascoli, the pointwise convergence is locally uniform. Consequently, the histories converge on compact time intervals, and dominated convergence in \eqref{eq:integral-operator} yields
\[
u_\infty^\sigma=\calA^\sigma u_\infty^\sigma.
\]
Both bounding profiles in \eqref{eq:iteration-order} tend to $0$ as $t\to-\infty$ and to $K^\sigma$ as $t\to+\infty$. Squeezing gives the same limits for $u_\infty^\sigma$. Hence $u_\infty^\sigma\in\Gamma^\sigma$, and Lemma~\ref{lem:operator-profile} identifies it as a monotone heteroclinic solution.
\end{proof}

The iteration theorem identifies its limit as a heteroclinic without a uniqueness assumption. Within the uniqueness regime, that limit can be identified more precisely with the previously constructed orbit.

\begin{corollary}[Identification of the iteration limit below the uniqueness threshold]
\label{cor:iteration-limit-unique}
Assume
\[
0<\varepsilon<1/3,
\qquad
0\leq\tau<\tau_0(\varepsilon),
\]
and let the hypotheses of Theorem~\ref{thm:one-sided-iteration} hold. Then there is $s_\infty\in\R$ such that
\[
u_\infty^\sigma(t)=u_*^\sigma(t+s_\infty),\qquad t\in\R.
\]
Consequently,
\[
u_n^\sigma\longrightarrow u_*^\sigma(\,\cdot+s_\infty)
\]
locally uniformly as $n\to\infty$.
\end{corollary}

\begin{proof}
Theorem~\ref{thm:one-sided-iteration} gives a heteroclinic $u_\infty^\sigma\in\Gamma^\sigma$. Undoing the transformation \eqref{eq:upper-transform} or \eqref{eq:lower-transform} yields a solution of \eqref{eq:model} from $P_-$ to $P_+$ when $\sigma=+$, or from $P_-$ to $P_0$ when $\sigma=-$. In the stated delay range, Theorem~\ref{thm:uniqueness-heteroclinics} makes it a time translate of $z^\sigma$. Returning to the transformed variables proves the claim.
\end{proof}

\begin{remark}
The exact profile $u_*^\sigma$ is used to establish a lower bound, not to evaluate the iterates in \eqref{eq:monotone-iterates}. The constructive step is to find an explicit upper solution satisfying \eqref{eq:upper-orders-translate}. Common end states alone do not guarantee this ordering; the constructions below verify it directly.
\end{remark}

\begin{remark}
For arbitrary delays, the theorem identifies the limit as a monotone heteroclinic in the prescribed order interval. Only under $0\leq\tau<\tau_0(\varepsilon)$ does the uniqueness theorem identify its orbit up to time translation. For numerical comparison, one may choose a representative by a phase condition such as
\[
u_1(0)=\frac{K_1^\sigma}{2}.
\]
\end{remark}

\subsection{Explicit two-component upper solutions}
\label{subsec:explicit-upper-solutions}

The iteration theorem now reduces the construction to an explicit upper profile that dominates a translate of the exact connection. We build it in three stages: a positive exponential tail near $P_-$, a short monotone transition, and the constant terminal state. The argument applies to both branches, with each component controlled separately. Recall from Section~\ref{sec:asymptotics} the positive eigenvector $q$, the characteristic matrix $\mathscr M$, and the quadratic vectors $n^\sigma$. For $s>\lambda_u$, $\Delta_-(s)>0$ and $\mathscr M(s)^{-1}$ has strictly positive entries; this positivity will allow us to choose a quadratic correction with a strict residual margin.

For a history $\phi\in\calI^\sigma$, set
\[
p=\phi_1(0),
\qquad
v=\phi_2(0),
\qquad
v_\tau=\phi_2(-\tau).
\]
The transformed vector fields can be written explicitly as
\begin{align}
F_1^+(\phi)
&=-x_-y_-p-y_-p^2+(x_-+p)(1-x_--p)v_\tau,
\label{eq:Fplus-explicit}\\
F_2^+(\phi)
&=(1-y_-)p-(x_-+\varepsilon)v-pv,
\nonumber
\end{align}
and
\begin{align}
F_1^-(\phi)
&=-x_-y_-p+y_-p^2+(x_--p)(1-x_-+p)v_\tau,
\label{eq:Fminus-explicit}\\
F_2^-(\phi)
&=(1-y_-)p-(x_-+\varepsilon)v+pv.
\nonumber
\end{align}

The leading term of the left tail follows the unstable mode $q$. Rather than matching the exact quadratic coefficient, we choose its correction to leave a strictly positive margin in the differential inequality. To this end, take $\eta^\sigma\in\R^2$ with $\eta^\sigma\gg n^\sigma$ componentwise; one possible choice is
\begin{equation}
\label{eq:eta-choice}
\eta_i^\sigma=\max\{n_i^\sigma,0\}+1,
\qquad i=1,2,
\end{equation}
and set
\begin{equation}
\label{eq:r-sigma}
r^\sigma=\mathscr M(2\lambda_u)^{-1}\eta^\sigma\gg0.
\end{equation}
For $\delta>0$, define the left tail
\begin{equation}
\label{eq:left-upper-tail}
\Phi_\delta^\sigma(t)
=
\delta e^{\lambda_u t}q
+
\delta^2e^{2\lambda_u t}r^\sigma,
\qquad t\leq0.
\end{equation}

\begin{lemma}
\label{lem:left-tail-upper}
For each $\sigma\in\{+,-\}$ there exists $\delta_\sigma>0$ such that, whenever $0<\delta\leq\delta_\sigma$, the function $\Phi_\delta^\sigma$ is componentwise increasing, takes values in $[0,K^\sigma]$, and satisfies
\[
(\Phi_\delta^\sigma)'(t)
\geq F^\sigma((\Phi_\delta^\sigma)_t),
\qquad t\leq0.
\]
\end{lemma}

\begin{proof}
Because $q$ and $r^\sigma$ are strictly positive, $\Phi_\delta^\sigma$ is componentwise increasing. Its maximum on $(-\infty,0]$ occurs at $t=0$ and tends to zero with $\delta$, so a sufficiently small $\delta$ keeps the entire tail in $[0,K^\sigma]$.

The leading term solves the linearized equation because $\mathscr M(\lambda_u)q=0$. Substituting the two-term tail into \eqref{eq:Fplus-explicit}--\eqref{eq:Fminus-explicit} leaves the residual, uniformly for $t\leq0$,
\begin{equation}
\label{eq:tail-residual-expansion}
(\Phi_\delta^\sigma)'(t)
-F^\sigma((\Phi_\delta^\sigma)_t)
=
\delta^2e^{2\lambda_u t}
\bigl(\mathscr M(2\lambda_u)r^\sigma-n^\sigma\bigr)
+R_\delta^\sigma(t),
\end{equation}
where
\[
\|R_\delta^\sigma(t)\|
\leq C_\sigma\delta^3e^{3\lambda_u t},
\qquad t\leq0,
\]
for a constant $C_\sigma$ independent of $\delta$ and $t$. By \eqref{eq:r-sigma}, the quadratic coefficient is $\eta^\sigma-n^\sigma\gg0$. After division by $\delta^2e^{2\lambda_u t}$, the norm of the remainder is at most $C_\sigma\delta e^{\lambda_u t}\leq C_\sigma\delta$. Thus one sufficiently small choice of $\delta$ makes the residual nonnegative for every $t\leq0$.
\end{proof}

We next connect this tail to the terminal state. Its value at the joining point is
\begin{equation}
\label{eq:w-delta}
w_\delta^\sigma=\Phi_\delta^\sigma(0)
=\delta q+\delta^2r^\sigma.
\end{equation}
After reducing $\delta_\sigma$ if necessary, $0\ll w_\delta^\sigma\ll K^\sigma$. Since $F^\sigma$ depends only on $\phi_1(0)$, $\phi_2(0)$, and $\phi_2(-\tau)$, each component is bounded above on $\calI^\sigma$. Set
\begin{equation}
\label{eq:M-sigma}
M_i^\sigma
=
\max\left\{0,
\sup_{\phi\in\calI^\sigma}F_i^\sigma(\phi)
\right\},
\qquad i=1,2.
\end{equation}
Choose the transition time $T_\sigma>0$ short enough that its slope in each component dominates this bound:
\begin{equation}
\label{eq:T-sigma-condition}
\frac{K_i^\sigma-w_{\delta,i}^\sigma}{T_\sigma}
\geq M_i^\sigma,
\qquad i=1,2.
\end{equation}
If $M_i^\sigma=0$, that component imposes no restriction on $T_\sigma$.

The resulting profile is
\begin{equation}
\label{eq:explicit-upper-solution}
\overline u_\delta^\sigma(t)
=
\begin{cases}
\Phi_\delta^\sigma(t), & t\leq0,\\[1mm]
w_\delta^\sigma+
\dfrac{t}{T_\sigma}
\bigl(K^\sigma-w_\delta^\sigma\bigr),
&0<t<T_\sigma,\\[3mm]
K^\sigma, & t\geq T_\sigma.
\end{cases}
\end{equation}
It follows the exponential tail to $t=0$, rises linearly to $K^\sigma$, and then stays there. The last region still requires a separate check: for a time after the transition, its delayed history need not be constant.

\begin{proposition}[Explicit upper solutions for both branches]
\label{prop:explicit-upper-solutions}
For each $\sigma\in\{+,-\}$ and all sufficiently small $\delta>0$, the profile $\overline u_\delta^\sigma$ defined in \eqref{eq:explicit-upper-solution} belongs to $\Gamma^\sigma$ and is an upper solution in the sense of Definition~\ref{def:upper-solution}.
\end{proposition}

\begin{proof}
The three pieces meet continuously, and each is componentwise nondecreasing. The resulting profile is locally absolutely continuous and has the endpoint limits
\[
\lim_{t\to-\infty}\overline u_\delta^\sigma(t)=0,
\qquad
\lim_{t\to+\infty}\overline u_\delta^\sigma(t)=K^\sigma.
\]
It also remains in the required order interval:
\[
0\leq\overline u_\delta^\sigma(t)\leq K^\sigma,
\qquad t\in\R.
\]
Thus $\overline u_\delta^\sigma\in\Gamma^\sigma$.

We verify the differential inequality on the three pieces. Lemma~\ref{lem:left-tail-upper} handles $t<0$. On the linear transition, the choice of $T_\sigma$ gives
\[
(\overline u_{\delta,i}^\sigma)'(t)
=
\frac{K_i^\sigma-w_{\delta,i}^\sigma}{T_\sigma}
\geq M_i^\sigma
\geq F_i^\sigma((\overline u_\delta^\sigma)_t),
\qquad i=1,2,
\]
because every history $(\overline u_\delta^\sigma)_t$ belongs to $\calI^\sigma$.

For $t\geq T_\sigma$, the current value is $K^\sigma$ but the delayed component may still be smaller. We therefore check the two branches separately.

For the upper branch, suppose that
\[
\phi(0)=K^+,
\qquad
0\leq\phi\leq K^+.
\]
The current state in the original variables is $P_+$, whereas the delayed second component satisfies
\[
y_-+\phi_2(-\tau)\leq y_+.
\]
The equilibrium identity at $P_+$ then gives
\[
F_1^+(\phi)
=x_+(1-x_+)
\bigl(\phi_2(-\tau)-K_2^+\bigr)
\leq0,
\qquad
F_2^+(\phi)=0.
\]
Both components of $F^+(\phi)$ are therefore nonpositive, as required for a constant upper profile.

For the lower branch, if
\[
\phi(0)=K^-=P_-,
\qquad
0\leq\phi\leq K^-,
\]
the current state in the original variables is $P_0=(0,0)$. Both components of the vector field therefore vanish regardless of the delayed value:
\[
F^-(\phi)
=-G(\widehat{P_-}-\phi)
=0.
\]
Thus the constant part satisfies the upper-solution inequality for the lower branch as well.

The inequality holds away from the joining times $0$ and $T_\sigma$, and hence almost everywhere on $\R$. Local absolute continuity accommodates those two corners, completing the proof.
\end{proof}

To apply the iteration theorem, we must also place a translate of the exact heteroclinic below this upper profile. The principal-mode asymptotics provide the needed comparison on the infinite left tail; farther to the right, the positivity of the transition and the terminal plateau complete it.

\begin{corollary}[Domination of a translated exact profile]
\label{lem:upper-dominates-under-asymptotics}
Fix $\sigma\in\{+,-\}$. For every sufficiently small $\delta>0$, there exists $a_\sigma\in\R$ such that
\begin{equation}
\label{eq:explicit-upper-dominates}
u_*^\sigma(t+a_\sigma)
\leq
\overline u_\delta^\sigma(t),
\qquad t\in\R.
\end{equation}
Consequently, $\overline u_\delta^\sigma$ satisfies all hypotheses of Theorem~\ref{thm:one-sided-iteration}.
\end{corollary}

\begin{proof}
Let $\mathbf 1=(1,1)^{\mathsf T}$. The positive principal coefficient in \eqref{eq:principal-mode-asymptotic} implies that, for every $\eta>0$, there is $T_\eta<0$ such that
\[
u_*^\sigma(s)
\leq e^{\lambda_u s}(c_\sigma q+\eta\mathbf 1),
\qquad s\leq T_\eta,
\]
componentwise. Fix $\eta>0$ and choose $a_\sigma<0$ sufficiently negative that $a_\sigma\leq T_\eta$ and
\[
e^{\lambda_u a_\sigma}(c_\sigma q_i+\eta)
\leq\delta q_i,
\qquad i=1,2.
\]
Then $t+a_\sigma\leq T_\eta$ whenever $t\leq0$, and the left-tail comparison follows:
\[
\begin{aligned}
u_*^\sigma(t+a_\sigma)
&\leq e^{\lambda_u(t+a_\sigma)}
(c_\sigma q+\eta\mathbf 1)\\
&\leq\delta e^{\lambda_u t}q\\
&\leq\Phi_\delta^\sigma(t)
=\overline u_\delta^\sigma(t).
\end{aligned}
\]
Thus the ordering holds throughout $(-\infty,0]$.

On the compact transition interval $[0,T_\sigma]$, $u_*^\sigma(t+a_\sigma)\to0$ uniformly as $a_\sigma\to-\infty$, while the upper profile has the fixed positive lower bound
\[
\overline u_\delta^\sigma(t)\geq w_\delta^\sigma\gg0.
\]
Decreasing $a_\sigma$ further, without disturbing the left-tail comparison, gives
\[
u_*^\sigma(t+a_\sigma)
\leq\overline u_\delta^\sigma(t),
\qquad 0\leq t\leq T_\sigma.
\]
For $t\geq T_\sigma$, the terminal plateau gives the remaining inequality:
\[
u_*^\sigma(t+a_\sigma)
\leq K^\sigma
=\overline u_\delta^\sigma(t).
\]
Together, the three regions prove \eqref{eq:explicit-upper-dominates}.
\end{proof}

\begin{remark}
The principal-mode expansion in Theorem~\ref{thm:principal-mode-asymptotics} supplies more than a backward decay rate. The positive vector $c_\sigma q$ permits a componentwise comparison with the exponential upper tail and thereby anchors the global translation argument.
\end{remark}

\begin{remark}
The profile \eqref{eq:explicit-upper-solution} has two coupled components, each with its own transition slope. The common transition time $T_\sigma$ is chosen to make both slopes dominate their respective vector-field components throughout the history order interval.
\end{remark}

\subsection{Endpoint-adapted upper solutions}
\label{subsec:endpoint-adapted-upper-solutions}

The upper solutions just constructed reach $K^\sigma$ in finite time and then remain constant. We now keep the same left tail $\Phi_\delta^\sigma$ but replace the terminal plateau with a decaying right tail. This allows the profile to reflect the spectral behavior at its destination while retaining the upper-solution property. The two terminal equilibria require different tails: a stable eigenmode at $P_+$ and a Jordan-type decay at $P_0$.

\subsubsection{A stable-mode tail for the connection to $P_+$}

For the branch approaching $P_+$, it is convenient to measure the remaining distance to the terminal state. Set
\[
W(t)=K^+-u(t)
=
\begin{pmatrix}
p(t)\\
v(t)
\end{pmatrix}.
\]
Because $P_-+K^+=P_+$, the deficit $W$ satisfies
\begin{align}
p'(t)
&=
-a_+p(t)+k_+v(t-\tau)
+y_+p(t)^2
-(1-2x_+)p(t)v(t-\tau)
-p(t)^2v(t-\tau),
\label{eq:pplus-deficit}\\
v'(t)
&=
m_+p(t)-b_+v(t)+p(t)v(t).
\nonumber
\end{align}
Write the right-hand side of \eqref{eq:pplus-deficit} as $\mathcal L_+(W_t)+N_+(W_t)$, where $\mathcal L_+$ is the linearization at $P_+$ and $N_+$ contains the nonlinear terms. An upper solution for $u=K^+-W$ will follow from a suitable lower differential inequality for this deficit.

The leading decay is governed by the positive stable eigenvector $q_s$ and its root $\lambda_s$. We add a smaller correction with exponent $\mu_+$: it must decay faster than $e^{\lambda_s t}$ but more slowly than the quadratic scale $e^{2\lambda_s t}$. We also keep $\mu_+>-a_+$ to obtain the required sign of the resolvent. Thus choose
\begin{equation}
\label{eq:mu-plus-choice}
\max\{-a_+,2\lambda_s\}
<
\mu_+
<
\lambda_s<0.
\end{equation}
This interval is nonempty because $-a_+<\lambda_s<0$. On $s>-a_+$, the identity $e^{s\tau}\Delta_+(s)=h_+(s)-\varepsilon^2$ and the strict increase of $h_+$ from Lemma~\ref{lem:dominant-stable-root-plus} show that
\[
\Delta_+(\mu_+)<0.
\]
Also, $\mu_+>-a_+$ makes every entry of the adjugate matrix
\[
\begin{pmatrix}
\mu_++b_+ & k_+e^{-\mu_+\tau}\\
m_+ & \mu_++a_+
\end{pmatrix}
\]
strictly positive. Dividing this matrix by $\det\mathscr M_+(\mu_+)=\Delta_+(\mu_+)<0$ shows that
\[
\mathscr M_+(\mu_+)^{-1}\ll0.
\]

At order $\rho^2e^{2\lambda_st}$, the nonlinear term generated by the leading mode $\rho e^{\lambda_st}q_s$ has coefficient
\[
n_s=
\begin{pmatrix}
y_+-(1-2x_+)d_se^{-\lambda_s\tau}\\[1mm]
d_s
\end{pmatrix}.
\]
To control this term regardless of the sign of its first component, choose
\[
\eta_s=|n_s|+\mathbf{1},
\qquad
\mathbf{1}=(1,1)^{\mathsf T},
\]
with componentwise absolute value. The sign of the inverse then makes the correction vector
\begin{equation}
\label{eq:r-stable-plus}
r_s
=
-\mathscr M_+(\mu_+)^{-1}\eta_s
\gg0.
\end{equation}

For $\rho>0$, we use these two modes to form a deficit and its associated right-tail profile:
\begin{equation}
\label{eq:right-tail-plus}
W_\rho^+(t)
=
\rho e^{\lambda_st}q_s
+
\rho^2e^{\mu_+t}r_s,
\qquad
R_\rho^+(t)
=
K^+-W_\rho^+(t).
\end{equation}

\begin{lemma}
\label{lem:right-tail-plus}
For all sufficiently small $\rho>0$, the profile $R_\rho^+$ is componentwise increasing on $[-\tau,\infty)$, satisfies
\[
0\ll R_\rho^+(t)\ll K^+,
\qquad
t\geq-\tau,
\]
and
\[
(R_\rho^+)'(t)
\geq
F^+((R_\rho^+)_t),
\qquad
t\geq0.
\]
Moreover,
\[
K^+-R_\rho^+(t)
=
\rho e^{\lambda_st}q_s
+
o(e^{\lambda_st})
\qquad
(t\to+\infty).
\]
\end{lemma}

\begin{proof}
Both $q_s$ and $r_s$ are strictly positive, while $\lambda_s$ and $\mu_+$ are negative. Consequently,
\[
(W_\rho^+)'(t)\ll0.
\]
Thus $R_\rho^+=K^+-W_\rho^+$ is componentwise increasing. At the left endpoint of the proposed tail, we can make the deficit small enough that
\[
0\ll W_\rho^+(-\tau)\ll K^+.
\]
Its monotonicity then yields
\[
0\ll R_\rho^+(t)\ll K^+,
\qquad
t\geq-\tau.
\]

It remains to verify the differential inequality. The leading mode cancels from the linear residual because
\[
\mathscr M_+(\lambda_s)q_s=0,
\]
while the correction contributes a negative vector:
\[
\mathscr M_+(\mu_+)r_s=-\eta_s.
\]
Collecting these terms and the quadratic contribution $n_s$ gives, uniformly for $t\geq0$,
\[
\begin{aligned}
&(W_\rho^+)'(t)
-\mathcal L_+((W_\rho^+)_t)
-N_+((W_\rho^+)_t)
\\
&\qquad
=
-\rho^2e^{\mu_+t}
\left[
\eta_s
+
e^{(2\lambda_s-\mu_+)t}n_s
\right]
+\mathcal R_\rho^+(t),
\end{aligned}
\]
where
\[
\|\mathcal R_\rho^+(t)\|
\leq
C_+\rho^3e^{\mu_+t},
\qquad
t\geq0,
\]
for a constant $C_+>0$ independent of $\rho$ and $t$. Here the mixed quadratic terms and the cubic term have been absorbed into $\mathcal R_\rho^+$; their exponential rates are no larger than $e^{\mu_+t}$ on $t\geq0$.

The choice of $\mu_+$ ensures
\[
2\lambda_s<\mu_+,
\]
so
\[
0<
e^{(2\lambda_s-\mu_+)t}
\leq1,
\qquad
t\geq0.
\]
By the definition of $\eta_s$, this gives the uniform componentwise bound
\[
\eta_s+
e^{(2\lambda_s-\mu_+)t}n_s
\geq\mathbf{1}.
\]
Taking $\rho$ small enough that $C_+\rho<1$, the remainder cannot reverse the sign of the residual. Hence
\[
(W_\rho^+)'(t)
\leq
\mathcal L_+((W_\rho^+)_t)
+
N_+((W_\rho^+)_t).
\]
Reversing the deficit transformation gives precisely
\[
(R_\rho^+)'(t)
\geq
F^+((R_\rho^+)_t).
\]

Finally, the correction decays faster than the leading stable mode, since $\mu_+<\lambda_s$ implies
\[
e^{\mu_+t}
=
o(e^{\lambda_st}),
\qquad
t\to+\infty,
\]
and the asserted asymptotic formula follows.
\end{proof}

\subsubsection{A Jordan-adapted tail for the connection to $P_0$}

For the exact lower connection, the deficit from $K^-$ coincides with the original profile:
\[
K^--u^-(t)
=
P_--u^-(t)
=
z^-(t).
\]
We therefore write
\[
W(t)
=
K^--u(t)
=
\begin{pmatrix}
p(t)\\
v(t)
\end{pmatrix}.
\]
Along the exact connection, $W=z^-$ solves \eqref{eq:model}; in these coordinates, its equations are
\begin{align}
p'(t)
&=
-\varepsilon p(t)
+p(t)v(t-\tau)(1-p(t)),
\label{eq:pzero-deficit}\\
v'(t)
&=
p(t)-\varepsilon v(t)-p(t)v(t).
\nonumber
\end{align}
As shown in Section~\ref{sec:spectrum}, the linearization at $P_0$ has a double eigenvalue $-\varepsilon$ with a Jordan block. Its decay combines $e^{-\varepsilon t}$ with $t e^{-\varepsilon t}$, suggesting different leading forms for the two components of $W$.

We add to the first component a correction that decays faster than the linear mode but more slowly than its quadratic interaction. To keep the second component decreasing throughout the delayed history interval, choose
\begin{equation}
\label{eq:nu-zero-choice}
-2\varepsilon<\nu<-\varepsilon,
\qquad
\kappa\geq\tau+\frac{1}{\varepsilon}.
\end{equation}
In particular, $\gamma=2\varepsilon+\nu>0$. The nonlinear interaction will be controlled by the finite quantity
\[
S_\gamma(\kappa)
=
\sup_{t\geq0}
(t+\kappa)e^{-\gamma t}
=
\begin{cases}
\kappa,
& \gamma\kappa\geq1,\\[2mm]
\dfrac{1}{\gamma}e^{-1+\gamma\kappa},
& \gamma\kappa<1.
\end{cases}
\]
Choose the correction amplitude so that
\[
C>S_\gamma(\kappa).
\]
For $\rho>0$, define the Jordan-adapted deficit and the corresponding right-tail profile by
\begin{equation}
\label{eq:right-tail-minus-deficit}
W_\rho^-(t)
=
\begin{pmatrix}
\rho e^{-\varepsilon t}
+
C\rho^2e^{\nu t}\\[2mm]
\rho(t+\kappa)e^{-\varepsilon t}
\end{pmatrix},
\qquad
R_\rho^-(t)
=
K^--W_\rho^-(t).
\end{equation}

\begin{lemma}
\label{lem:right-tail-minus}
Let $\rho>0$ satisfy
\[
\rho\leq
\frac{C-S_\gamma(\kappa)}{C\kappa}.
\]
Suppose also that $\rho$ is sufficiently small to ensure
\[
0\ll W_\rho^-(-\tau)\ll K^-.
\]
Then $R_\rho^-$ is componentwise increasing on $[-\tau,\infty)$, satisfies
\[
0\ll R_\rho^-(t)\ll K^-,
\qquad
t\geq-\tau,
\]
and
\[
(R_\rho^-)'(t)
\geq
F^-((R_\rho^-)_t),
\qquad
t\geq0.
\]
\end{lemma}

\begin{proof}
Write $W_\rho^-=(p,v)^{\mathsf T}$. The first component decreases because $\nu<0$:
\[
p'(t)
=
-\varepsilon\rho e^{-\varepsilon t}
+
\nu C\rho^2e^{\nu t}
<0.
\]
For the second component, the choice of $\kappa$ gives
\[
v'(t)
=
\rho e^{-\varepsilon t}
\left[
1-\varepsilon(t+\kappa)
\right]
\leq0,
\qquad
t\geq-\tau.
\]
Thus $W_\rho^-$ is componentwise nonincreasing on $[-\tau,\infty)$, and $R_\rho^-$ is componentwise nondecreasing there.

Both components of $W_\rho^-$ remain strictly positive on this interval. Together with the bound at $-\tau$, their monotonicity therefore gives
\[
0\ll R_\rho^-(t)\ll K^-,
\qquad
t\geq-\tau.
\]

We next compare $W_\rho^-$ with the vector field in \eqref{eq:pzero-deficit}. In the first component, the correction has the favorable sign
\[
p'(t)+\varepsilon p(t)
=
C\rho^2(\nu+\varepsilon)e^{\nu t}
<0.
\]
For $t\geq0$, the bounds just proved give $0<p(t)<x_-<1$ and $v(t-\tau)>0$. Thus the nonlinear term in the first equation is positive, and the residual satisfies
\[
\begin{aligned}
&p'(t)
-\left[
-\varepsilon p(t)
+p(t)v(t-\tau)(1-p(t))
\right]
\\
&\qquad
=
C\rho^2(\nu+\varepsilon)e^{\nu t}
-p(t)v(t-\tau)(1-p(t))
\leq0.
\end{aligned}
\]

The second component is where the correction amplitude $C$ is needed. The Jordan term obeys the exact identity
\[
v'(t)+\varepsilon v(t)
=
\rho e^{-\varepsilon t},
\]
and comparison with the second equation leaves the residual
\[
\begin{aligned}
&v'(t)
-\left[
p(t)-\varepsilon v(t)-p(t)v(t)
\right]
\\
&\qquad
=
-C\rho^2e^{\nu t}
+p(t)v(t).
\end{aligned}
\]
It remains to bound $p(t)v(t)$ by $C\rho^2e^{\nu t}$. Dividing by the positive factor $\rho^2e^{\nu t}$ gives
\[
\begin{aligned}
\frac{p(t)v(t)}{\rho^2e^{\nu t}}
&=
(t+\kappa)e^{-(2\varepsilon+\nu)t}
+
C\rho(t+\kappa)e^{-\varepsilon t}
\\
&=
(t+\kappa)e^{-\gamma t}
+
C\rho(t+\kappa)e^{-\varepsilon t}.
\end{aligned}
\]
The definition of $S_\gamma(\kappa)$ bounds the first term by $S_\gamma(\kappa)$. Since $\kappa\geq1/\varepsilon$, the function $(t+\kappa)e^{-\varepsilon t}$ is nonincreasing on $[0,\infty)$, so the second term is at most $C\rho\kappa$. Consequently, the condition on $\rho$ gives
\[
\frac{p(t)v(t)}{\rho^2e^{\nu t}}
\leq
S_\gamma(\kappa)+C\rho\kappa
\leq C.
\]
Equivalently,
\[
p(t)v(t)
\leq
C\rho^2e^{\nu t},
\]
which makes the second residual nonpositive and yields
\[
v'(t)
\leq
p(t)-\varepsilon v(t)-p(t)v(t).
\]

The two componentwise estimates together show that
\[
(W_\rho^-)'(t)
\leq
G((W_\rho^-)_t),
\qquad
t\geq0.
\]
Finally, $K^-=P_-$ and $F^-(\phi)=-G(\widehat{P_-}-\phi)$. Reversing the deficit transformation therefore turns the last inequality into
\[
(R_\rho^-)'(t)
\geq
F^-((R_\rho^-)_t).
\]
\end{proof}

\subsubsection{Delay-compatible gluing}

The two right tails reflect different terminal spectra, but the same joining argument attaches either one to the left tail $\Phi_\delta^\sigma$. The essential compatibility condition is imposed at $-\tau$: because both pieces are increasing, it places the entire left history below the right tail. A short transition then connects their values at $t=0$ without losing the upper-solution inequality.

\begin{lemma}[Delay-compatible gluing]
\label{lem:delay-compatible-gluing}
Fix $\sigma\in\{+,-\}$, and let
\[
R^\sigma:[-\tau,\infty)\longrightarrow[0,K^\sigma]
\]
be componentwise nondecreasing and locally absolutely continuous, with
\[
\lim_{t\to+\infty}R^\sigma(t)=K^\sigma,
\]
and suppose that
\[
(R^\sigma)'(t)
\geq
F^\sigma((R^\sigma)_t),
\qquad\text{for almost every }t\geq0.
\]
Suppose that $\delta>0$ is small enough for Lemma~\ref{lem:left-tail-upper} to apply and that the two pieces satisfy the strict history separation
\[
w_\delta^\sigma
=
\Phi_\delta^\sigma(0)
<
R^\sigma(-\tau).
\]
Choose a transition time
\[
0<T\leq\frac{1}{1+\varepsilon},
\]
and use the gap at $t=0$ to define the positive slope
\[
d^\sigma
=
\frac{R^\sigma(0)-w_\delta^\sigma}{T}
\gg0.
\]
Then
\begin{equation}
\label{eq:adapted-upper-general}
\overline u_{\mathrm{ad}}^\sigma(t)
=
\begin{cases}
\Phi_\delta^\sigma(t),
& t\leq0,\\[1mm]
R^\sigma(t)-(T-t)d^\sigma,
& 0<t<T,\\[1mm]
R^\sigma(t),
& t\geq T,
\end{cases}
\end{equation}
belongs to $\Gamma^\sigma$ and is an upper solution.
\end{lemma}

\begin{proof}
The separation at the oldest point of the history extends to every $s\in[-\tau,0]$:
\[
\Phi_\delta^\sigma(s)
\leq
\Phi_\delta^\sigma(0)
<
R^\sigma(-\tau)
\leq
R^\sigma(s).
\]
On the transition interval, set
\[
M^\sigma(t)
=
R^\sigma(t)-(T-t)d^\sigma.
\]
Then
\[
M^\sigma(0)=w_\delta^\sigma,
\qquad
M^\sigma(T)=R^\sigma(T).
\]
Since $R^\sigma$ is nondecreasing, its derivative is componentwise nonnegative almost everywhere. Thus
\[
(M^\sigma)'(t)
=
(R^\sigma)'(t)+d^\sigma
\gg0.
\]
The transition is therefore componentwise increasing. It also remains below the right tail:
\[
M^\sigma(t)\leq R^\sigma(t),
\qquad
0\leq t\leq T.
\]
Its initial value is $w_\delta^\sigma\gg0$, and $R^\sigma(t)\leq K^\sigma$; hence
\[
0\leq M^\sigma(t)\leq K^\sigma.
\]

The endpoint identities for $M^\sigma$ make the three pieces in \eqref{eq:adapted-upper-general} continuous at both joins. The assembled profile is locally absolutely continuous and componentwise nondecreasing, with limits $0$ at $-\infty$ and $K^\sigma$ at $+\infty$. Thus it belongs to $\Gamma^\sigma$.

The first estimate in the proof orders the left piece below $R^\sigma$ on $[-\tau,0]$, and the transition lies below it as well. Every history used at a time $t\geq0$ therefore satisfies
\[
(\overline u_{\mathrm{ad}}^\sigma)_t
\leq
R^\sigma_t.
\]

To check the differential inequality across the transition, use $B=(1+\varepsilon)I_2$. For almost every $0<t<T$,
\[
\begin{aligned}
(M^\sigma)'(t)+BM^\sigma(t)
&=
(R^\sigma)'(t)+BR^\sigma(t)
\\
&\quad
+
\left[I_2-B(T-t)\right]d^\sigma.
\end{aligned}
\]
Because $(1+\varepsilon)T\leq1$, the matrix multiplying $d^\sigma$ has nonnegative entries:
\[
I_2-B(T-t)\geq0.
\]
The right-tail inequality gives $(R^\sigma)'(t)+BR^\sigma(t)\geq H^\sigma(R^\sigma_t)$. Combining it with the history ordering and the monotonicity of $H^\sigma$ yields
\[
\begin{aligned}
(M^\sigma)'(t)+BM^\sigma(t)
&\geq
(R^\sigma)'(t)+BR^\sigma(t)
\\
&\geq
H^\sigma(R^\sigma_t)
\\
&\geq
H^\sigma((\overline u_{\mathrm{ad}}^\sigma)_t).
\end{aligned}
\]
Here the last step uses Lemma~\ref{lem:compensated-monotonicity}. Subtracting the compensation term gives
\[
(M^\sigma)'(t)
\geq
F^\sigma((\overline u_{\mathrm{ad}}^\sigma)_t).
\]

For $t\geq T$, the current value agrees with $R^\sigma(t)$, although the delayed history may still meet an earlier piece. The same history ordering handles this case: for almost every $t\geq T$,
\[
\begin{aligned}
(\overline u_{\mathrm{ad}}^\sigma)'(t)
+B\overline u_{\mathrm{ad}}^\sigma(t)
&=
(R^\sigma)'(t)+BR^\sigma(t)
\\
&\geq
H^\sigma(R^\sigma_t)
\\
&\geq
H^\sigma((\overline u_{\mathrm{ad}}^\sigma)_t).
\end{aligned}
\]
Thus the upper-solution inequality holds on the right tail as well.

On $t<0$, the entire history lies in the left piece, so Lemma~\ref{lem:left-tail-upper} supplies the remaining inequality. The two joining times do not affect the almost-everywhere condition, and the proof is complete.
\end{proof}

The tails from Lemmas~\ref{lem:right-tail-plus} and \ref{lem:right-tail-minus} are increasing, approach their respective terminal vectors, and satisfy the differential inequality required in Lemma~\ref{lem:delay-compatible-gluing}. Fix admissible parameters for either tail. Its value at $-\tau$ is strictly positive, while $w_\delta^\sigma=\Phi_\delta^\sigma(0)\to0$ as $\delta\to0$. Reducing $\delta$ then provides the required history separation and gives an endpoint-adapted upper solution for either branch.

\begin{proposition}[Endpoint-adapted upper solutions]
\label{prop:endpoint-adapted-upper-solutions}
For each $\sigma\in\{+,-\}$, the parameters in Lemma~\ref{lem:right-tail-plus} or Lemma~\ref{lem:right-tail-minus}, as appropriate, can be chosen so that, for all sufficiently small $\delta>0$, the profile $\overline u_{\mathrm{ad}}^\sigma$ in \eqref{eq:adapted-upper-general} belongs to $\Gamma^\sigma$ and is an upper solution.

For the branch ending at $P_+$, its right deficit follows the dominant stable mode:
\[
K^+-\overline u_{\mathrm{ad}}^+(t)
=
\rho e^{\lambda_st}q_s
+
o(e^{\lambda_st}),
\qquad
t\to+\infty.
\]
For the branch ending at $P_0$, the deficit retains the Jordan-adapted form exactly:
\[
K^--\overline u_{\mathrm{ad}}^-(t)
=
\begin{pmatrix}
\rho e^{-\varepsilon t}
+
C\rho^2e^{\nu t}\\[1mm]
\rho(t+\kappa)e^{-\varepsilon t}
\end{pmatrix},
\qquad
t\geq T.
\]
\end{proposition}

To start the descending iteration from one of these profiles, we place a translate of the exact connection below its common left tail. Once their histories are ordered at $t=0$, comparison carries the inequality through the transition and along the right tail.

\begin{corollary}[Domination of a translated heteroclinic]
\label{cor:adapted-upper-dominates}
For each endpoint-adapted upper solution $\overline u_{\mathrm{ad}}^\sigma$ constructed above, there exists $a_\sigma\in\R$ such that
\[
u_*^\sigma(t+a_\sigma)
\leq
\overline u_{\mathrm{ad}}^\sigma(t),
\qquad
t\in\R.
\]
Consequently, the endpoint-adapted profile can be used as $u_0^\sigma$ in Theorem~\ref{thm:one-sided-iteration}.
\end{corollary}

\begin{proof}
The two upper constructions share the same left tail. The principal-mode estimate used in Corollary~\ref{lem:upper-dominates-under-asymptotics} therefore allows us to choose $a_\sigma$ sufficiently negative that
\[
u_*^\sigma(t+a_\sigma)
\leq
\delta e^{\lambda_ut}q
\leq
\Phi_\delta^\sigma(t)
=
\overline u_{\mathrm{ad}}^\sigma(t),
\qquad
t\leq0.
\]
This orders their histories at $t=0$:
\[
(u_*^\sigma(\cdot+a_\sigma))_0
\leq
(\overline u_{\mathrm{ad}}^\sigma)_0.
\]
The histories of both profiles stay in $\calI^\sigma$, so Lemma~\ref{lem:solution-upper-comparison} propagates the ordering for every $t\geq0$.
\end{proof}

\subsection{Numerical truncation}
The integral operator acts on the whole real line, whereas a computation must begin at a finite time. Fix $L>0$ and prescribe the explicit left tail as the history at that boundary:
\[
u(t)=\Phi_\delta^\sigma(t),
\qquad -L-\tau\leq t\leq-L.
\]
Variation of constants from $-L$ then gives, for $t\geq-L$, the truncated operator
\begin{equation}
\label{eq:truncated-operator}
(\calA_L^\sigma u)(t)
=
e^{-B(t+L)}u(-L)
+
\int_{-L}^{t}
e^{-B(t-s)}H^\sigma(u_s)\,ds.
\end{equation}
The first term carries the prescribed value at $-L$ into the computational interval. It is essential: truncating the integral in \eqref{eq:integral-operator} without this boundary contribution would define a different approximation.

During the first delay interval, $-L\leq s\leq-L+\tau$, the value at $s-\tau$ may lie outside the computational interval. The prescribed tail supplies these values; later delayed values come from the numerical grid or, when they fall between grid points, from interpolation.

For descending iteration, either $\overline u_\delta^\sigma$ or the endpoint-adapted profile $\overline u_{\mathrm{ad}}^\sigma$ provides an initial upper iterate; both use the same left history $\Phi_\delta^\sigma$. For direct forward integration or collocation, one may instead prescribe on $[-L-\tau,-L]$ the second-order asymptotic history proved in Section~\ref{sec:asymptotics}:
\[
u_{\mathrm{as}}^\sigma(t;c)
=
ce^{\lambda_ut}q
+c^2e^{2\lambda_ut}r_{\mathrm{as}}^\sigma.
\]
A time translation changes the positive phase parameter $c$. The distinction between the two quadratic vectors matters here: $r_{\mathrm{as}}^\sigma$ is the coefficient of the exact orbit, while $r^\sigma$ was chosen to give the upper profile a strict differential-inequality margin.

To make a computation reproducible, one should state $L$, the quadrature and interpolation rules, the phase convention, and a stopping criterion, for example
\[
\max_{t\in[-L,L]}
\|u_{n+1}^\sigma(t)-u_n^\sigma(t)\|<\mathrm{tol}.
\]
The computed profile should also be checked as $L$ increases and the temporal grid is refined. Such sensitivity checks assess the numerical result, but a rigorous error bound would additionally require separate control of truncation, interpolation, and quadrature errors.

\subsection{Numerical comparison of the upper-solution initializations}
\label{subsec:numerical-comparison}

We now compare the piecewise-linear and endpoint-adapted upper solutions as initial profiles for the same discretized iteration. This isolates the effect of the initialization. Set
\[
\varepsilon=0.2,
\qquad
\tau=1.
\]
The corresponding nontrivial equilibria are
\[
P_-
\approx
(0.05358984,\,0.21132487),
\qquad
P_+
\approx
(0.74641016,\,0.78867513),
\]
while the delay threshold is
\[
\tau_0(0.2)\approx31.1123.
\]
Because $\tau=1<\tau_0(0.2)$, these parameters lie within the uniqueness regime of Theorem~\ref{thm:uniqueness-heteroclinics}.

Both branches use the same left-tail amplitude and transition time,
\[
\delta=0.01,
\qquad
T=0.8.
\]
The shared unstable mode at $P_-$ has
\[
\lambda_u\approx0.0935939223,
\qquad
q\approx
\begin{pmatrix}
1\\
2.2716360141
\end{pmatrix},
\]
and the positive corrections that define the two left tails in \eqref{eq:left-upper-tail} are
\[
r^+
\approx
\begin{pmatrix}
22.15754532\\
41.91479229
\end{pmatrix},
\qquad
r^-
\approx
\begin{pmatrix}
10.64602409\\
26.47114620
\end{pmatrix}.
\]

For $P_-\to P_+$, the terminal stable mode is described by
\[
\lambda_s\approx-0.4588609154,
\qquad
q_s\approx
\begin{pmatrix}
1\\
0.4334431180
\end{pmatrix}.
\]
The endpoint-adapted tail uses this mode with
\[
\mu_+\approx-0.5237680250,
\qquad
r_s\approx
\begin{pmatrix}
33.83610697\\
13.52673371
\end{pmatrix},
\qquad
\rho_+=0.095.
\]

For $P_-\to P_0$, the Jordan-adapted tail uses
\[
\nu=-0.3,
\qquad
\kappa=6,
\qquad
C=8,
\qquad
\rho_-=0.025.
\]

For both initializations, we evaluate the truncated operator \eqref{eq:truncated-operator} on
\[
[-L,L],
\qquad
L=80,
\]
with uniform step
\[
h=0.02.
\]
Because
\[
\tau=50h,
\]
each delayed argument lands on a grid point, so no delay interpolation is needed in this experiment. The analytic tail $\Phi_\delta^\sigma$ supplies values to the left of $-L$, and its value at $t=-L$ fixes the numerical phase for both runs.

Let
\[
t_j=-L+jh,
\qquad
H_{n,j}^\sigma
=
H^\sigma((u_n^\sigma)_{t_j}),
\qquad
\beta=1+\varepsilon=1.2.
\]
We interpolate the forcing $H^\sigma$ linearly on each interval $[t_{j-1},t_j]$. Applying variation of constants over that interval yields the recurrence
\begin{equation}
\label{eq:numerical-recurrence}
u_{n+1,j}^\sigma
=
E_hu_{n+1,j-1}^\sigma
+
A_hH_{n,j-1}^\sigma
+
B_hH_{n,j}^\sigma,
\end{equation}
where
\[
E_h=e^{-\beta h},
\]
and
\[
A_h
=
\frac{1-E_h(1+\beta h)}{\beta^2h},
\qquad
B_h
=
\frac{\beta h-1+E_h}{\beta^2h}.
\]
At the chosen step size, the coefficients are
\[
E_h\approx0.9762857098,
\qquad
A_h\approx0.0098414308,
\qquad
B_h\approx0.0099204777.
\]
Each iterate uses the same prescribed left boundary value:
\[
u_{n+1}^\sigma(-L)
=
\Phi_\delta^\sigma(-L).
\]

\begin{figure}[ht]
\centering
\begin{minipage}{0.48\textwidth}
\centering
\includegraphics[width=\linewidth]{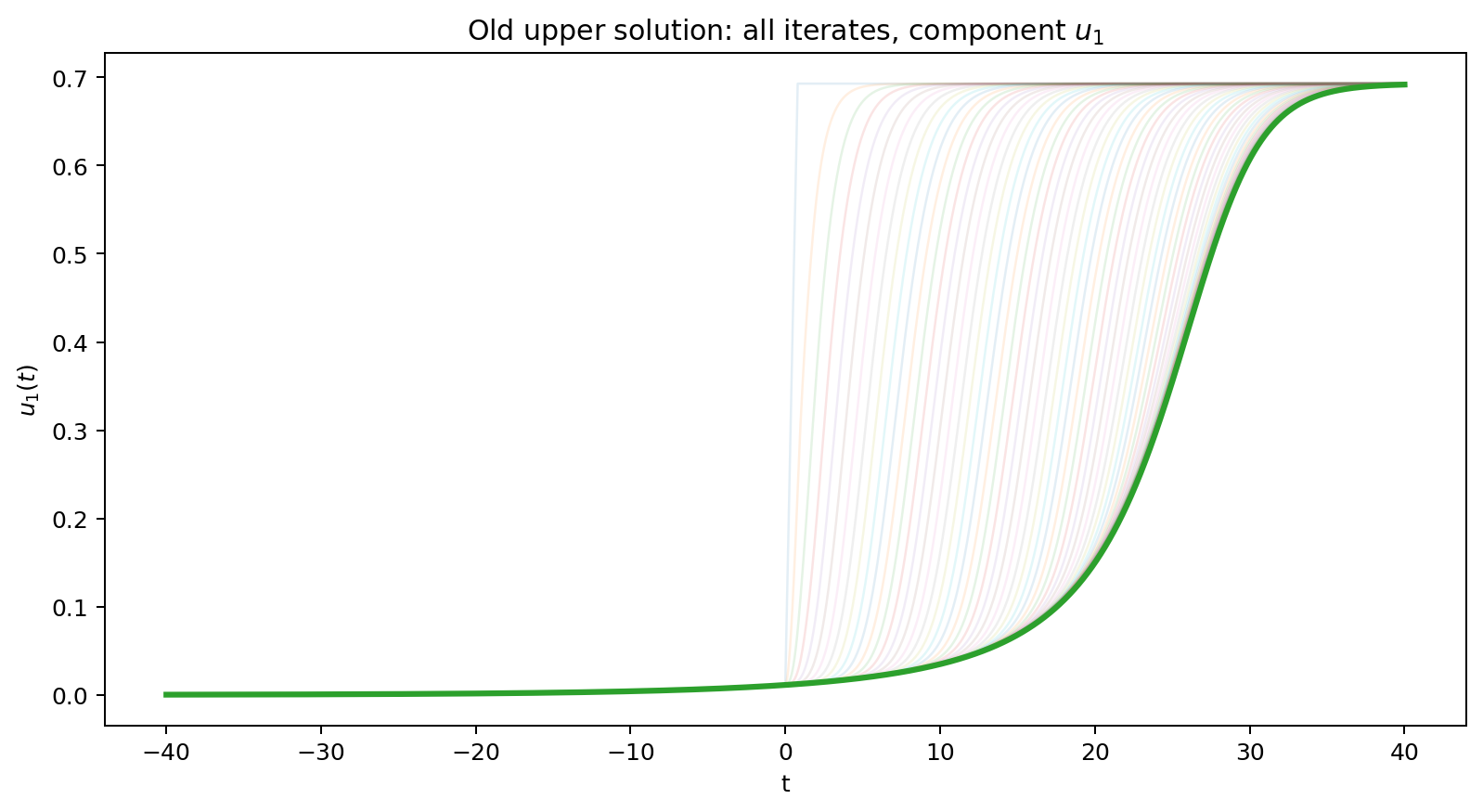}
\\[-1mm]
{\small (a) $u_1^+$}
\end{minipage}
\hfill
\begin{minipage}{0.48\textwidth}
\centering
\includegraphics[width=\linewidth]{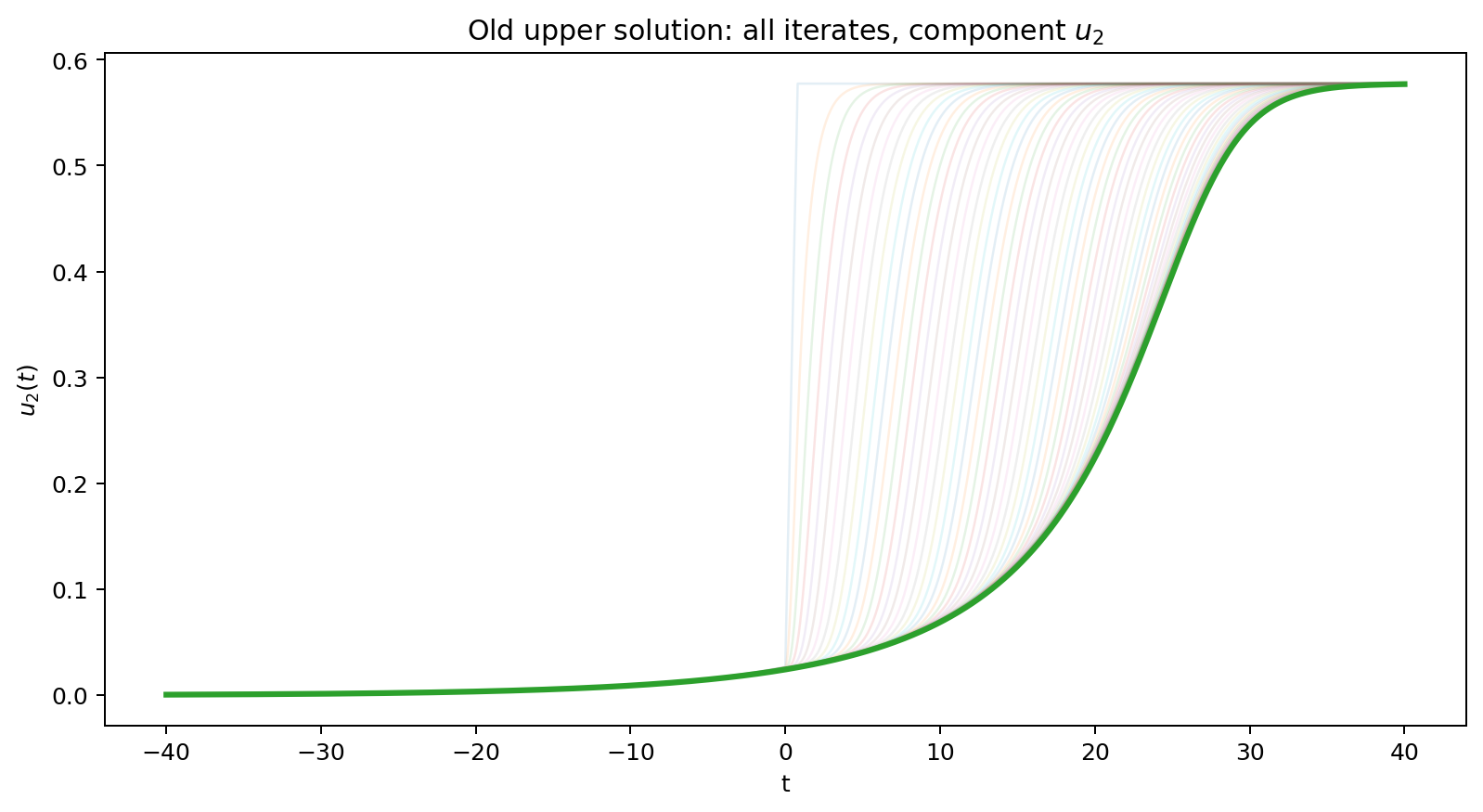}
\\[-1mm]
{\small (b) $u_2^+$}
\end{minipage}
\caption{Descending iterates for the connection $P_-\to P_+$ initialized with the piecewise-linear upper solution \eqref{eq:explicit-upper-solution}.}
\label{fig:upper-old-iterations}
\end{figure}

\begin{figure}[ht]
\centering
\begin{minipage}{0.48\textwidth}
\centering
\includegraphics[width=\linewidth]{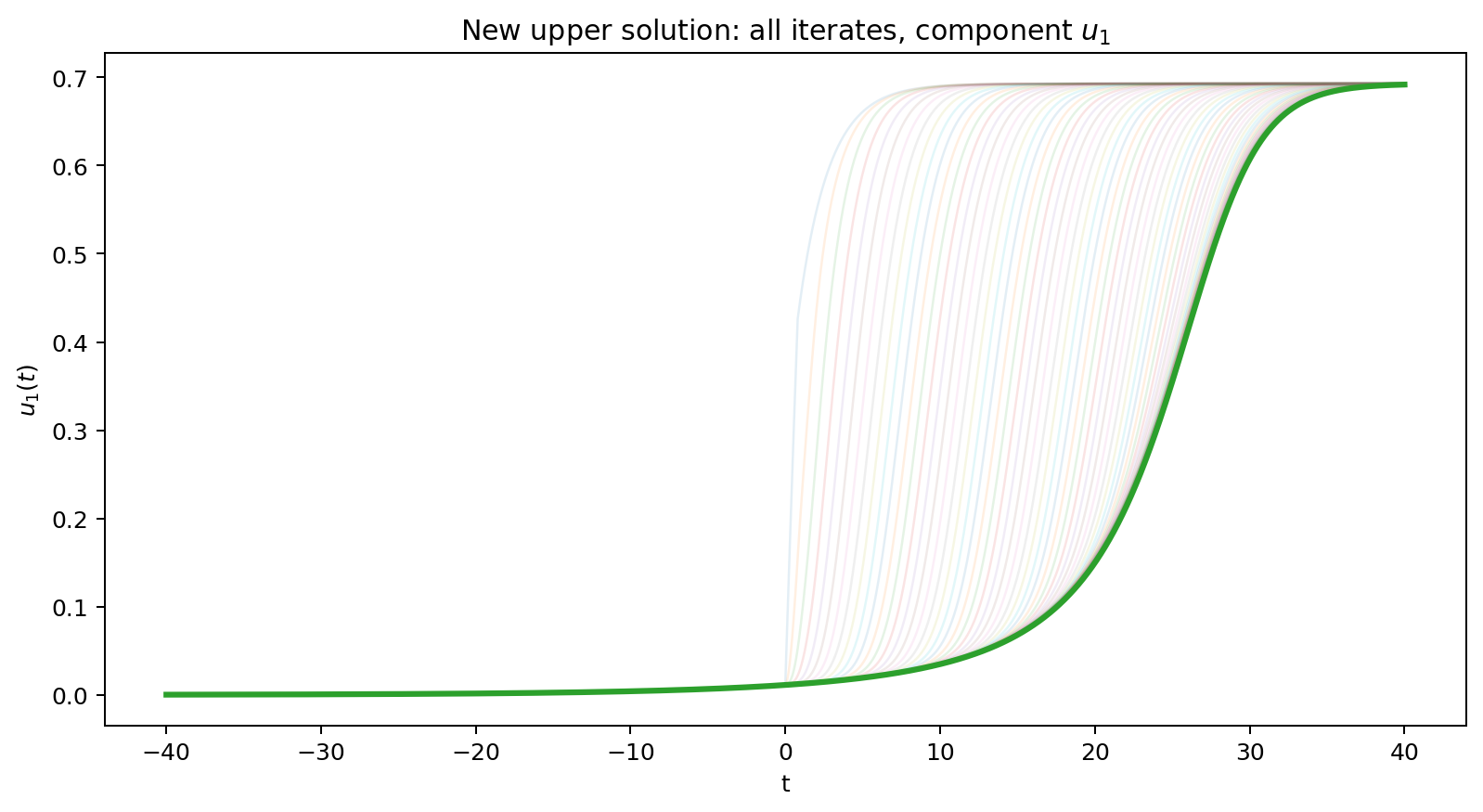}
\\[-1mm]
{\small (a) $u_1^+$}
\end{minipage}
\hfill
\begin{minipage}{0.48\textwidth}
\centering
\includegraphics[width=\linewidth]{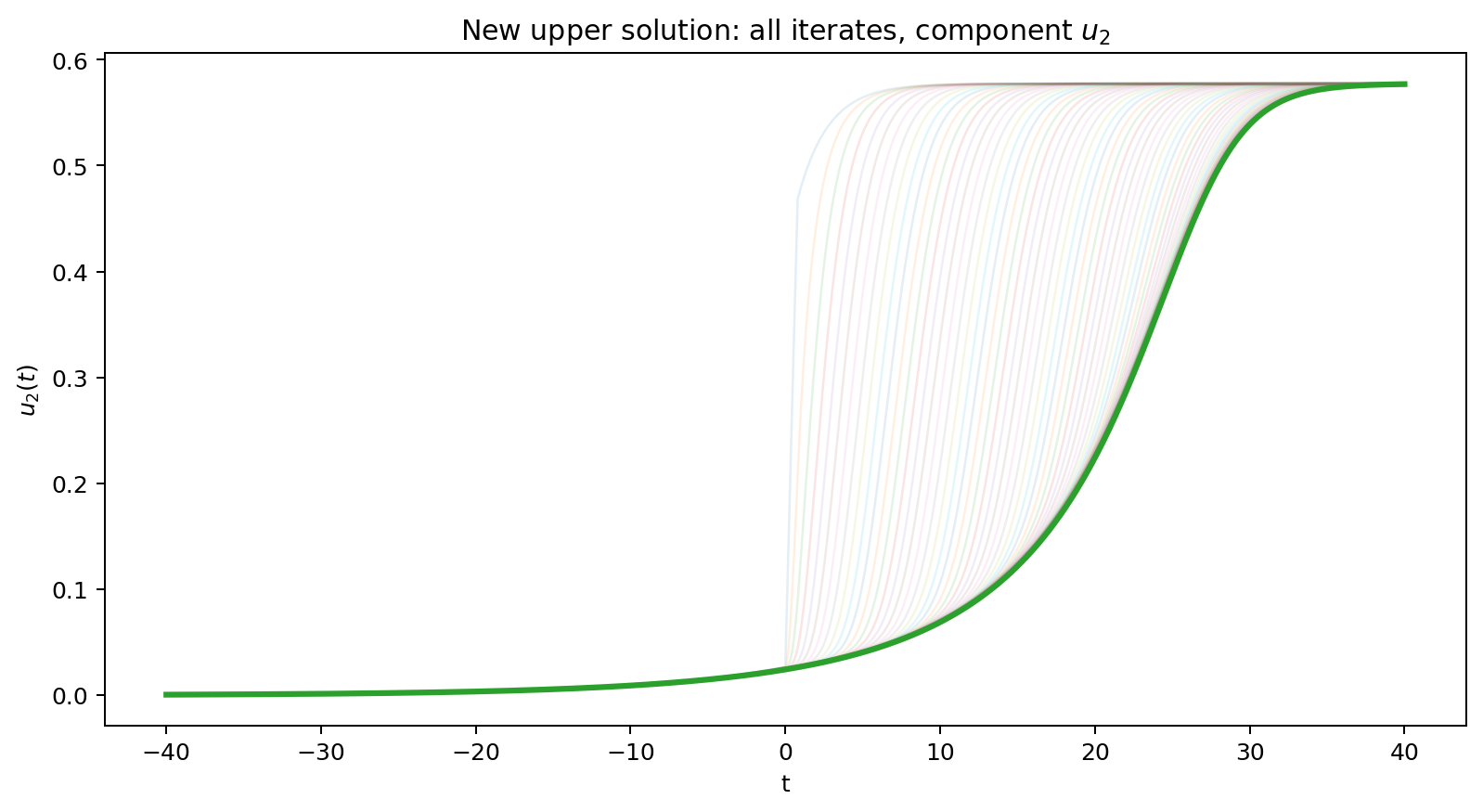}
\\[-1mm]
{\small (b) $u_2^+$}
\end{minipage}
\caption{Descending iterates for the connection $P_-\to P_+$ initialized with the endpoint-adapted upper solution from Proposition~\ref{prop:endpoint-adapted-upper-solutions}.}
\label{fig:upper-adapted-iterations}
\end{figure}

We apply the same stopping rule to each run: the maximum change between successive grid profiles must satisfy
\[
E_n^\sigma
:=
\max_{t_j\in[-L,L]}
\left\|
u_{n+1}^\sigma(t_j)-u_n^\sigma(t_j)
\right\|_\infty
<
10^{-8}.
\]

For $P_-\to P_+$, the piecewise-linear profile \eqref{eq:explicit-upper-solution} gives the initial defect
\[
E_0^+\approx0.459052,
\]
while the endpoint-adapted profile gives
\[
E_{0,\mathrm{ad}}^+\approx0.270840.
\]
Their descending iterates are shown in Figures~\ref{fig:upper-old-iterations} and \ref{fig:upper-adapted-iterations}, respectively. The defect falls below $10^{-2}$ at iterations $49$ and $48$, respectively; both runs reach the stopping threshold $10^{-8}$ at $n=160$.

\begin{figure}[ht]
\centering
\begin{minipage}{0.48\textwidth}
\centering
\includegraphics[width=\linewidth]{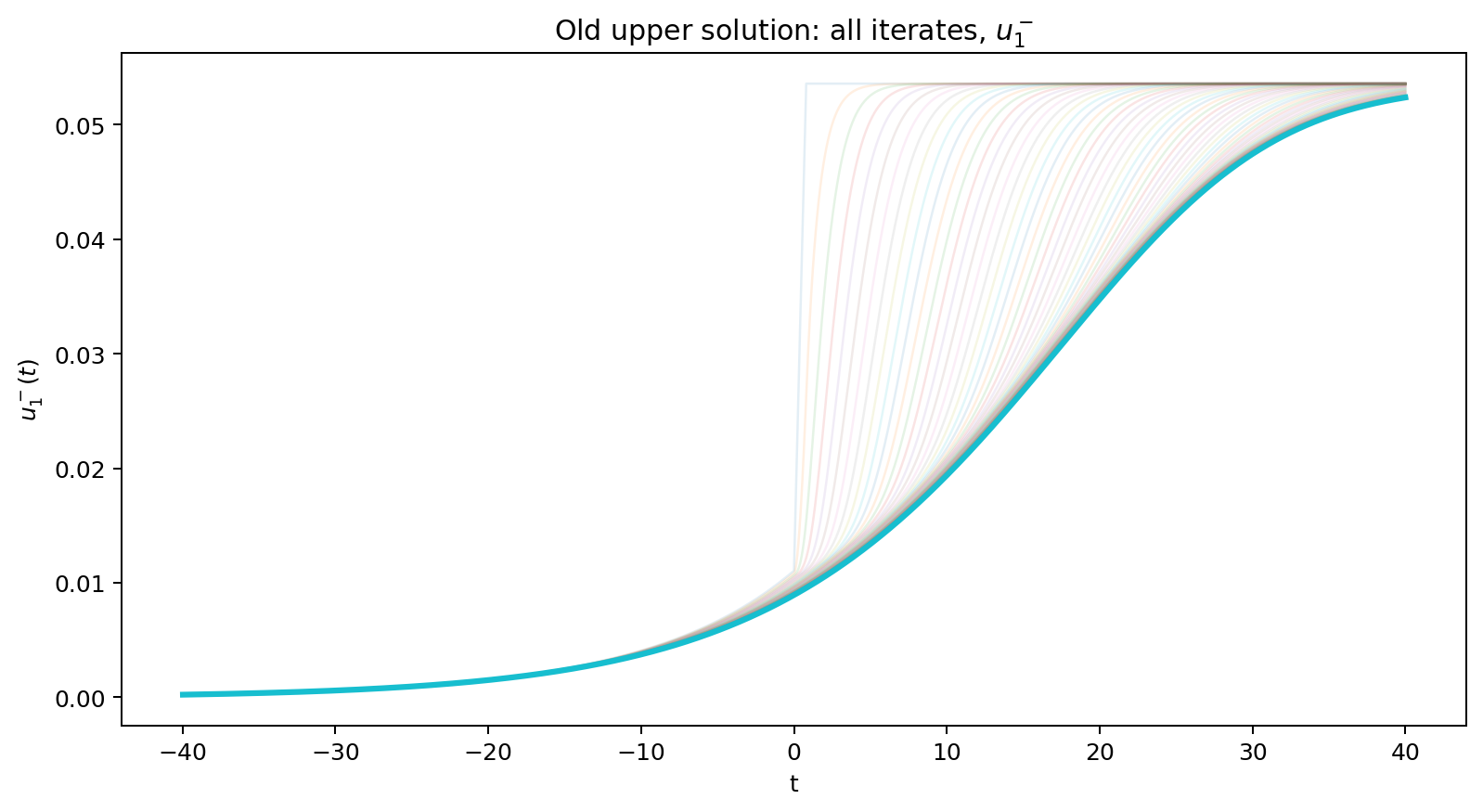}
\\[-1mm]
{\small (a) $u_1^-$}
\end{minipage}
\hfill
\begin{minipage}{0.48\textwidth}
\centering
\includegraphics[width=\linewidth]{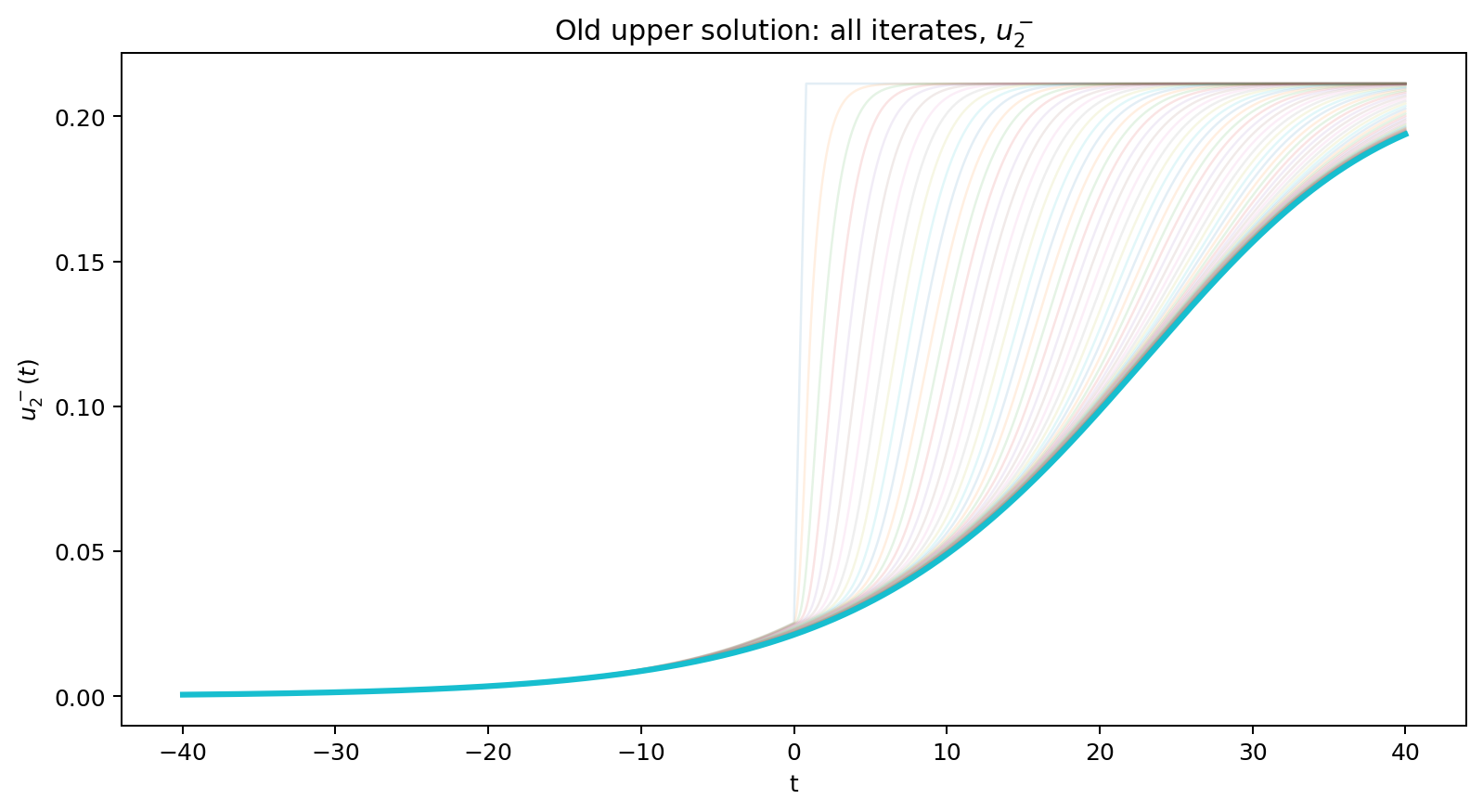}
\\[-1mm]
{\small (b) $u_2^-$}
\end{minipage}
\caption{Descending iterates for the connection $P_-\to P_0$ initialized with the piecewise-linear upper solution \eqref{eq:explicit-upper-solution}.}
\label{fig:lower-old-iterations}
\end{figure}

\begin{figure}[ht]
\centering
\begin{minipage}{0.48\textwidth}
\centering
\includegraphics[width=\linewidth]{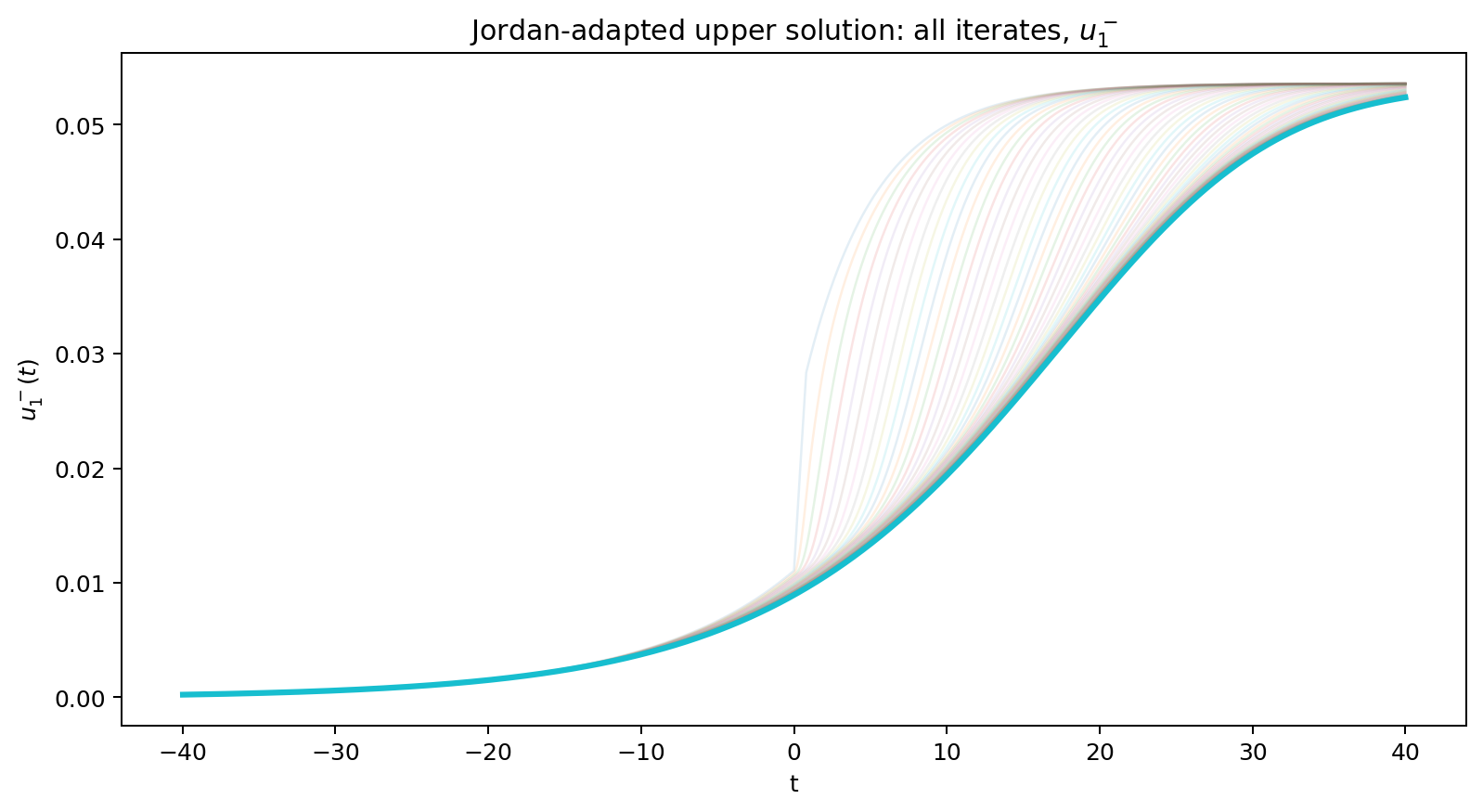}
\\[-1mm]
{\small (a) $u_1^-$}
\end{minipage}
\hfill
\begin{minipage}{0.48\textwidth}
\centering
\includegraphics[width=\linewidth]{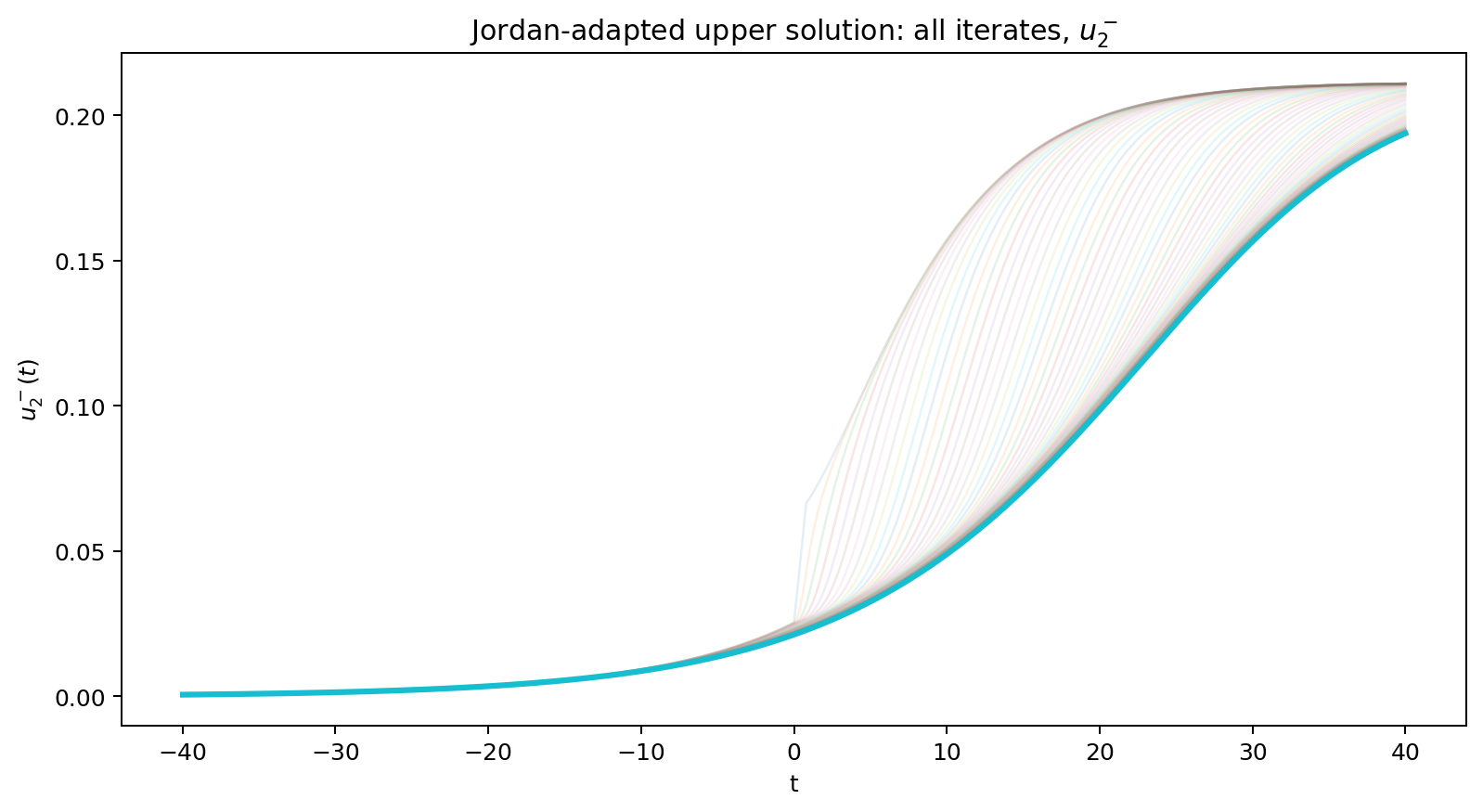}
\\[-1mm]
{\small (b) $u_2^-$}
\end{minipage}
\caption{Descending iterates for the connection $P_-\to P_0$ initialized with the Jordan-adapted upper solution from Proposition~\ref{prop:endpoint-adapted-upper-solutions}.}
\label{fig:lower-adapted-iterations}
\end{figure}

For $P_-\to P_0$, the corresponding initial defects are
\[
E_0^-\approx0.11966290,
\qquad
E_{0,\mathrm{ad}}^-\approx0.02379030.
\]
Figures~\ref{fig:lower-old-iterations} and \ref{fig:lower-adapted-iterations} show the two descending sequences. The defect falls below $10^{-2}$ at iterations $22$ and $15$, respectively; both reach $10^{-8}$ at $n=167$.

Thus, for these parameters, the endpoint-adapted profiles reduce the initial iteration defect, most noticeably for the branch approaching $P_0$. The later iteration counts are similar under the common discretization. These observations describe the computed iterates and do not establish an error bound for the truncated scheme.

\section{Discussion and further directions}
\label{sec:discussion}
Delayed polymerase availability can induce extinction in models of RNA replication even when mutation and replication parameters remain fixed. This phenomenon, termed $\tau$-tipping, was identified numerically under functional complementation \cite{TurnerPRE} and subsequently recovered when mutant genomes also encode functional polymerases \cite{TurnerExtension}. Here, we complement these studies by establishing the existence, partial uniqueness, and constructive approximation of heteroclinic connections in a minimal delayed genome--polymerase system.

For every $0<\varepsilon<1/3$ and $\tau\geq0$, the dominant strong unstable manifold of $P_-$ supports two ordered connections: one approaches persistence at $P_+$ with nondecreasing genome and polymerase concentrations, while the other approaches extinction at $P_0$ with nonincreasing concentrations (Theorem~\ref{thm:two-heteroclinics}). Their existence for arbitrary delays shows that memory does not destroy these two nonoscillatory routes, even when additional unstable spectral modes may occur at the threshold equilibrium. Below the explicit spectral threshold $\tau_0(\varepsilon)$, these connections also exhaust all nonconstant complete trajectories emerging from $P_-$, up to time translation, without any monotonicity assumption on competing solutions (Theorem~\ref{thm:uniqueness-heteroclinics}).

The distinction between these outgoing connections and the boundary separating the basins is essential to interpreting their relationship with $\tau$-tipping. Our results establish that both connections and both stable terminal equilibria persist for every delay; they do not determine which initial histories approach each attractor or how the separating boundary changes with $\tau$. Thus, the ordered routes remain available even as the numerical studies report changes in attractor selection \cite{TurnerPRE}. The present analysis provides a rigorous reference structure for investigating those changes, rather than a characterization of basin reorganization itself.

The approximation results make this structure computationally accessible. Two-term backward asymptotic expansions support explicit upper solutions and a monotone iteration yielding rigorous descending enclosures. Endpoint-adapted profiles incorporate the dominant stable mode at $P_+$ and the Jordan-type decay at $P_0$. In the numerical examples, these profiles reduce the initial iteration defect, although the later convergence counts remain similar. These analytical enclosures should be distinguished from certified bounds for the finite-interval computation, which require additional estimates of truncation and discretization errors.

Two directions follow naturally. Mathematically, characterizing the basin boundary and its intersections with prescribed families of initial histories would directly address the geometry of $\tau$-tipping. The spectral threshold $\tau_0(\varepsilon)$ governs our uniqueness result, not extinction tipping, and the possible occurrence of additional connections beyond it remains unresolved. Biologically, measured polymerase activation times and molecular loss rates, together with extensions incorporating distributed delays and stochasticity, would help assess the relevance of these routes to particular viral systems. By establishing which ordered connections survive for every delay, our results provide a foundation for separating robust transition routes from the history-dependent selection of persistence or extinction.

\vspace{0.5cm}

\noindent\textbf{Funding:}  
AG has been partially supported by the internal regular research project RE2448106, funded by the Universidad del Bío-Bío. JS acknowledges support from grant PID2024-162434OB-I00,
funded by MICIU/\allowbreak AEI/\allowbreak
10.13039/\allowbreak 501100011033 and by ERDF/EU,
and from the Mar\'ia de Maeztu Program for Units of
Excellence in R\&D (grant CEX2020-001084-M).
Institutional support from the Generalitat de Catalunya
CERCA Program is also acknowledged.
MZ acknowledges support from the Agencia Estatal
de Investigaci\'on (Spain) through project PID2025-167764NB-I00.\\

\noindent\textbf{Author Contributions:}  
All authors contributed equally to the conceptualization, analysis, and writing of the manuscript.\\

\noindent\textbf{Data Availability:}  
No datasets were generated or analysed during the current study.\\

\noindent\textbf{Ethics Approval:}  
This article does not contain any studies with human participants or animals performed by any of the authors.

\bibliographystyle{abbrv}
\bibliography{Referencias_Bio_Delay}

\providecommand{\noopsort}[1]{}\providecommand{\singleletter}[1]{#1}%
\begin{thebibliography}{10}

\bibitem{BakerRost2020}
R.~E. Baker and G.~R{\"o}st.
\newblock Global dynamics of a novel delayed logistic equation arising from
  cell biology.
\newblock {\em J. Nonlinear Sci.}, 30:397--418, 2020.

\bibitem{Baranovich2013}
T.~Baranovich et~al.
\newblock T-705 (favipiravir) induces lethal mutagenesis in influenza {A H1N1}
  viruses in vitro.
\newblock {\em J. Virol.}, 87:3741--3751, 2013.

\bibitem{Bull2007}
J.~J. Bull, R.~Sanju{\'a}n, and C.~O. Wilke.
\newblock Theory of lethal mutagenesis for viruses.
\newblock {\em J. Virol.}, 81:2930--2939, 2007.

\bibitem{Crotty2001}
S.~Crotty, C.~E. Cameron, and R.~Andino.
\newblock {RNA} virus error catastrophe: direct molecular test by using
  ribavirin.
\newblock {\em Proc. Natl. Acad. Sci. USA}, 98:6895--6900, 2001.

\bibitem{Daijogo2011}
S.~Daijogo and B.~L. Semler.
\newblock Mechanistic intersections between picornavirus translation and {RNA}
  replication.
\newblock {\em Adv. Virus Res.}, 80:1--24, 2011.

\bibitem{DiekmannEtAl1995}
O.~Diekmann, S.~A. van Gils, S.~M. Verduyn~Lunel, and H.-O. Walther.
\newblock {\em Delay Equations: Functional-, Complex-, and Nonlinear Analysis},
  volume 110 of {\em Applied Mathematical Sciences}.
\newblock Springer-Verlag, New York, 1995.

\bibitem{Domingo2018}
E.~Domingo and C.~Perales.
\newblock Quasispecies and virus.
\newblock {\em Eur. Biophys. J.}, 47:443--457, 2018.

\bibitem{Eigen1971}
M.~Eigen.
\newblock Selforganization of matter and the evolution of biological
  macromolecules.
\newblock {\em Naturwissenschaften}, 58:465--523, 1971.

\bibitem{Eigen1989}
M.~Eigen, J.~McCaskill, and P.~Schuster.
\newblock The molecular quasispecies.
\newblock {\em Adv. Chem. Phys.}, 75:149--263, 1989.

\bibitem{Gamarnik1998}
A.~V. Gamarnik and R.~Andino.
\newblock Switch from translation to {RNA} replication in a positive-stranded
  {RNA} virus.
\newblock {\em Genes Dev.}, 12:2293--2304, 1998.

\bibitem{GomezTrofimchuk2011}
A.~Gomez and S.~Trofimchuk.
\newblock Monotone traveling wavefronts of the {KPP--Fisher} delayed equation.
\newblock {\em J. Differential Equations}, 250:1767--1787, 2011.

\bibitem{Kabinger2021}
F.~Kabinger et~al.
\newblock Mechanism of molnupiravir-induced {SARS-CoV-2} mutagenesis.
\newblock {\em Nat. Struct. Mol. Biol.}, 28:740--746, 2021.

\bibitem{Klema2015}
V.~J. Klema, R.~Padmanabhan, and K.~H. Choi.
\newblock Flaviviral replication complex: coordination between {RNA} synthesis
  and 5'-{RNA} capping.
\newblock {\em Viruses}, 7:4640--4656, 2015.

\bibitem{KrisztinWaltherWu1999}
T.~Krisztin, H.-O. Walther, and J.~Wu.
\newblock {\em Shape, Smoothness and Invariant Stratification of an Attracting
  Set for Delayed Monotone Positive Feedback}, volume~11 of {\em Fields
  Institute Monographs}.
\newblock American Mathematical Society, Providence, 1999.

\bibitem{Loeb1999}
L.~A. Loeb et~al.
\newblock Lethal mutagenesis of {HIV} with mutagenic nucleoside analogs.
\newblock {\em Proc. Natl. Acad. Sci. USA}, 96:1492--1497, 1999.

\bibitem{Miller2011}
C.~L. Miller.
\newblock Estress granules and virus replication.
\newblock {\em Future Virol.}, 6:1329--1338, 2011.

\bibitem{Mine2012}
A.~Mine, K.~Hyodo, Y.~Tajima, K.~Kusumanegara, T.~Taniguchi, M.~Kaido, K.~Mise,
  H.~Taniguchi, and T.~Okuno.
\newblock Differential roles of hsp70 and hsp90 in the assembly of the
  replicase complex of a positive-strand {RNA} plant virus.
\newblock {\em J. Virol.}, 86:12091--12104, 2012.

\bibitem{Ortega2013}
A.~M. Ortega-Prieto et~al.
\newblock Extinction of hepatitis {C} virus by ribavirin in hepatoma cells
  involves lethal mutagenesis.
\newblock {\em PLoS One}, 8(8):e71039, 2013.

\bibitem{Sierra2007}
M.~Sierra et~al.
\newblock Foot-and-mouth disease virus mutant with decreased sensitivity to
  ribavirin: implications for error catastrophe.
\newblock {\em J. Virol.}, 81:2012--2024, 2007.

\bibitem{Smith1995}
H.~L. Smith.
\newblock {\em Monotone Dynamical Systems: An Introduction to the Theory of
  Competitive and Cooperative Systems}, volume~41 of {\em Mathematical Surveys
  and Monographs}.
\newblock American Mathematical Society, Providence, 1995.

\bibitem{Svitkin2005}
Y.~V. Svitkin, B.~Herdy, M.~Costa-Mattioli, A.-C. Gingras, B.~Raught, and
  N.~Sonenberg.
\newblock Eukaryotic translation initiation factor {4E} availability controls
  the switch between cap-dependent and internal ribosomal entry site-mediated
  translation.
\newblock {\em Mol. Cell Biol.}, 25:10556--10565, 2005.

\bibitem{TurnerPRE}
E.~A. Turner, F.~Crespo, J.~Gimeno, E.~Fontich, S.~F. Elena, and
  J.~Sardany\'es.
\newblock Lag-induced critical transitions to extinction in replicating
  systems: the $\ensuremath{\tau}$-tipping mechanism.
\newblock {\em Phys. Rev. E}, 114:024401, 2026.

\bibitem{TurnerExtension}
E.~A. Turner, F.~Crespo, N.~Morales, S.~F. Elena, and J.~Sardany{\'e}s.
\newblock Polymerase-mediated quasispecies dynamics: bifurcations,
  complementation, and robustness of {$\tau$}-tipping.
\newblock {\em arXiv preprint arXiv:2609.13310}, 2026.

\bibitem{Wang2025}
Q.~Wang, S.~Xu, W.~Shen, Y.~Wei, L.~Han, Z.~Wang, Y.~Yu, M.~Liu, J.~Liu,
  G.~Deng, H.~Chen, and Q.~Zhu.
\newblock N6-methyladnosine of v{RNA} facilitates influenza a virus replication
  by promoting the interaction of v{RNA} with polymerase proteins.
\newblock {\em Proc. Natl. Acad. Sci. USA}, 122:e2411554122, 2025.

\bibitem{WuZou2001}
J.~Wu and X.~Zou.
\newblock Traveling wave fronts of reaction-diffusion systems with delay.
\newblock {\em Journal of Dynamics and Differential Equations}, 13(3):651--687,
  2001.

\bibitem{WuZouErratum2008}
J.~Wu and X.~Zou.
\newblock Erratum to ``traveling wave fronts of reaction-diffusion systems with
  delays''.
\newblock {\em J. Dynam. Differential Equations}, 20:531--532, 2008.

\end{thebibliography}

\end{document}